\documentclass{amsart}
\usepackage{amsfonts}
\usepackage{bbm}
\usepackage{mathrsfs}
\usepackage{color}
\usepackage{amsmath}
\usepackage{bigdelim}
\usepackage{multirow}
\usepackage{amssymb}
\usepackage{indentfirst}
\usepackage{CJK}
\usepackage{fancyhdr}
\usepackage{amscd,amssymb,amsmath,graphicx,verbatim,xy}
\usepackage[TS1,OT1,T1]{fontenc}

\usepackage{amsthm}
\usepackage{hyperref}

\usepackage{amsmath}

\DeclareRobustCommand{\condBM}{%
  \texorpdfstring{\hyperref[def:BM]{\textup{(BM)}}}{(BM)}}
\DeclareRobustCommand{\condCPB}{%
  \texorpdfstring{\hyperref[def:CPB]{\textup{(CPB)}}}{(CPB)}}

\DeclareRobustCommand{\condMPG}{%
  \hyperref[def:MPG]{(\rm{MPG})}%
}
\DeclareRobustCommand{\condMSO}{%
  \hyperref[def:MSO]{(\rm{MSO})}%
}
\DeclareRobustCommand{\condMSOr}{%
  \hyperref[def:MSOr]{(\mathrm{MSO}_R)}%
}

\newtheorem{theorem}{Theorem}[section]
\newtheorem{lemma}[theorem]{Lemma}
\newtheorem{corollary}[theorem]{Corollary}
\newtheorem{proposition}[theorem]{Proposition}

\theoremstyle{definition}
\newtheorem{definition}[theorem]{Definition}
\newtheorem{example}[theorem]{Example}

\theoremstyle{remark}
\newtheorem{remark}[theorem]{Remark}
\numberwithin{equation}{section}
\newtheorem*{maintheorem}{Main Theorem}
\newtheorem*{theoremA}{Theorem A}
\newtheorem*{theoremB}{Theorem B}
\newtheorem*{theoremC}{Theorem C}
\newtheorem*{theoremD}{Theorem D}
\makeatletter
\newcommand{\namedtheoremlabel}[2]{%
    \phantomsection
    \def\@currentlabel{#2}%
    \label{#1}%
}
\makeatother
% ...

\begin{document}

\title[Bounded Composition Operators on Weighted Hardy Spaces]{Bounded Composition Operators on Weighted Hardy Spaces over the Polydisc and Multi-parameter Weight Regularization}	

	\author{Dequan Fan}
	\address{Dequan Fan, School of Mathematics, Jilin University, 130012, Changchun, P. R. China}
	\email{fandequan05@gmail.com}
	
	\author{Bingzhe Hou}
	\address{Bingzhe Hou, School of Mathematics, Jilin University, 130012, Changchun, P. R. China}
	\email{houbz@jlu.edu.cn}
        
	\author{Kui Ji}
	\address{School of Mathematical Sciences, Hebei Normal University, Shijiazhuang, Hebei 050024, China}
	\email{jikui@hebtu.edu.cn, jikuikui@163.com}
        
	\author{Yufang Xie}
	\address{School of Mathematical Sciences, Hebei Normal University, Shijiazhuang, Hebei 050024, China}
	\email{xieyufangmath@outlook.com}
	\date{}
	\thanks{}

\begin{abstract}
    We characterize the weighted Hardy spaces on the unit polydisc for which every holomorphic automorphism induces a bounded composition operator. Under the bounded coordinate multiplier hypothesis, this holds if and only if the weight satisfies multi-parameter slow oscillation and coordinate permutation boundedness, or equivalently, is uniformly comparable to a strictly permutation-invariant weight of multi-parameter polynomial growth. We identify the weaker low-degree condition needed for necessity and show by a bidisc example that boundedness of all automorphism-induced composition operators does not imply it. Furthermore, we also provide some applications concerned with weak homogeneity and finite Blaschke products.

\end{abstract} 
\maketitle

\setcounter{tocdepth}{2} 
\tableofcontents

\section{Introduction}

Let $d\geq 2$, let $\mathbb D^d$ be the unit polydisc, and write
$\mathbb N=\{0,1,2,\ldots\}$. Given a
strictly positive family $\rho=(\rho_\alpha)_{\alpha\in\mathbb N^d}$,
we consider the monomially weighted Hardy space $H_\rho^2(\mathbb D^d)$
with coefficient norm
\[
  \|f\|_\rho^2=\sum_{\alpha\in\mathbb N^d}|a_\alpha|^2\rho_\alpha^2,
  \qquad f(z)=\sum_{\alpha\in\mathbb N^d}a_\alpha z^\alpha.
\]
where \(z^{\alpha}=z_1^{\alpha_1}z_2^{\alpha_2}\ldots z_d^{\alpha_d}\).

We call $\rho$ admissible if
$\sum_\alpha |w^\alpha|^2/\rho_\alpha^2<\infty$ for every
$w\in\mathbb D^d$. In this case the coefficient space is realized
as a Hilbert space of holomorphic functions with bounded point
evaluations. The choice $\rho_\alpha=1$ gives the classical Hardy
space of the polydisc \cite{Rudin1969}. The weight need not factor
into one-variable weights. Here $\rho_\alpha^2$ is the coefficient weight
and $\rho_\alpha=\|z^\alpha\|_\rho$ is the monomial norm. Equivalently,
admissibility means that
\[
   \liminf_{|\alpha|\to\infty}
       (\rho_\alpha)^{1/|\alpha|}\geq 1,
   \qquad |\alpha|=\alpha_1+\cdots+\alpha_d,
\]
as shown in Proposition~1.2.

For a holomorphic self-map $\Phi$ of $\mathbb D^d$, the composition
operator is defined by $C_\Phi f=f\circ\Phi$. The boundedness problem
can be approached by fixing the function space and varying the symbol,
or by fixing a class of symbols and asking which weights admit their
bounded action. For general background, see \cite{CowenMacCluer1995,Shapiro1993}.
On the polydisc, the first approach has been developed for smooth
symbols, affine symbols, and maps satisfying rank conditions
\cite{KooStessinZhu2008,Bayart2011,Kosinski2023}. We take the second
approach, with the symbols ranging over $\operatorname{Aut}(\mathbb D^d)$.
Boundedness for every automorphism makes each change of variables a
bounded isomorphism of the space, since its inverse is induced by the
inverse automorphism. No common bound over the entire group is required.

The distinction between arbitrary self-maps and automorphisms already
matters on the disc. On the classical Hardy space, Littlewood's
subordination principle \cite{Littlewood1925} gives boundedness
for symbols fixing the origin, and the general case follows by factoring
out a disc automorphism; see also \cite{Shapiro1993}. In contrast, on the
Dirichlet space a self-map outside the space gives an unbounded
composition operator, as testing on the identity function shows.
Automorphisms therefore single out a different question: which
weights are preserved, up to equivalence of norms, by invertible
holomorphic changes of variables?

In one variable, Lef\`evre, Li, Queff\'elec, and Rodr\'iguez-Piazza
\cite{LLQR2025} proved that all disc automorphisms induce bounded
composition operators on a weighted Hardy space if and only if the
coefficient weight is slowly oscillating. The implication from boundedness for a single disc automorphism
that does not fix the origin to boundedness for every disc
automorphism already appears in Zorboska's thesis \cite{Zorboska1988}.
The criterion in \cite{LLQR2025} for all
holomorphic self-maps is a separate result: it requires the weight
to be both essentially decreasing and slowly oscillating.
In that paper, the sequence $\beta_n$ appears directly in the
squared norm $\sum_{n\geq 0}|a_n|^2\beta_n$. Thus, on a
coordinate slice of our space, the weight in their convention is
$\beta_{j,\alpha}(n)^2=\rho_{\widehat{\alpha}[j:n]}^2$.
Taking square roots changes the constants in a two-sided comparison,
but not the slow oscillation property. Polynomial-growth weights
provide a related framework for operator estimates, as developed in
\cite{Cowen1990,HouJiang2026}. Passing to the polydisc brings two
additional requirements. First, as every polydisc automorphism
factors into coordinatewise disc automorphisms and a coordinate
permutation \cite{Rudin1969}, the weight must also control the action
of permutations. Second, estimates for the one-variable coordinate
slices must be uniform in the remaining indices. In particular, the
comparison of degrees zero and one now involves infinitely many
slices rather than a single pair of weights. For fixed $j$, varying
only the $j$th coordinate gives an orthogonal decomposition into
one-variable slices. An automorphism acting in that coordinate
restricts to the corresponding one-variable composition operator on
each slice. Its global boundedness thus gives a uniform estimate on
the slice operators; boundedness on each slice alone would not
suffice for this conclusion.

A second motivation comes from weak homogeneity. In the one-variable
setting this asks whether an operator remains similar to its image
under each disc automorphism, with the image defined by functional
calculus \cite{BM,Ghara2020}. For the commuting coordinate
multiplication tuple $M_z=(M_{z_1},\ldots,M_{z_d})$, write
$M_{z_j}f=z_jf$. If $M_z$ is bounded and its Taylor joint spectrum
is contained in $\overline{\mathbb D}^{\,d}$, then the components of a
polydisc automorphism are holomorphic on a neighborhood of that
spectrum and can be applied to $M_z$ \cite{Taylor1970FC}.
Whenever both $C_\Phi$ and $C_{\Phi^{-1}}$ are bounded, the identity
\[
  C_\Phi M_{z_j}C_\Phi^{-1}=M_{\Phi_j}=\Phi_j(M_z),
  \qquad 1\leq j\leq d,
\]
exhibits one bounded invertible operator implementing the similarity
in every coordinate. This implication explains why bounded coordinate
multipliers form a natural setting for the problem.

The \textit{bounded multiplier hypothesis} \condBM{} has a concrete
weight formulation. If $u_\alpha=z^\alpha/\rho_\alpha$ and $e_j$ is
the $j$th coordinate vector, then
$M_{z_j}u_\alpha=(\rho_{\alpha+e_j}/\rho_\alpha)u_{\alpha+e_j}$.
The images of distinct normalized monomials are orthogonal, so
\[
   \|M_{z_j}\|
   =\sup_{\alpha\in\mathbb N^d}
       \frac{\rho_{\alpha+e_j}}{\rho_\alpha},
   \qquad 1\leq j\leq d,
\]
or, in terms of squared coefficient weights,
$\|M_{z_j}\|^2=\sup_{\alpha\in\mathbb N^d}
(\rho_{\alpha+e_j}^2/\rho_\alpha^2)$,
where an infinite supremum means that multiplication on the
polynomials has no bounded extension. The formula is the coordinate
version of the weighted-shift norm formula \cite{Shields1974}.

Two classical examples are the Bergman space with normalized product
area measure and the tensor-product Dirichlet space
\cite{ChattopadhyayEtAl2014}. For a broader family of Dirichlet-type spaces on the polydisc
and a study of the multipliers between them, see Jupiter and Redett \cite{JupiterRedett2006}. In our convention the squared monomial
norms are, respectively, $\prod_{k=1}^d(\alpha_k+1)^{-1}$ and
$\prod_{k=1}^d(\alpha_k+1)$, where the Dirichlet norm uses the
one-variable coefficients weighted by $n+1$. The adjacent ratios are
$\sqrt{(\alpha_j+1)/(\alpha_j+2)}$ and
$\sqrt{(\alpha_j+2)/(\alpha_j+1)}$. Thus the coordinate multipliers
have norms $1$ and $\sqrt{2}$, respectively. Both weights are
admissible and satisfy \condBM{}.

Under the bounded multiplier hypothesis \condBM{}, we characterize the admissible weights for which every automorphism of the polydisc induces a bounded composition operator. The characterization has two equivalent weight formulations: multi-parameter slow oscillation together with coordinate permutation boundedness, and uniform comparability to a strictly permutation-invariant weight of multi-parameter polynomial growth. We isolate the one-sided low-degree estimate needed in the necessity argument and give a bidisc example showing that boundedness of all automorphism-induced composition operators alone does not imply it. Section 1 develops the function-space and weight framework for these results and culminates in the main characterization.

\section{Preliminaries and Main Results}
\label{sec:prelim-main}


We begin with admissibility, the corresponding weighted Hardy spaces, and the coordinate slices and multiplication operators associated with them. We then record how uniform comparability of weights preserves boundedness, and introduce the conditions governing polynomial growth, coordinate permutations, and slow oscillation. We then state the \ref{thm:main-new} and present the results used in its proof.

\subsection{Weighted Hardy spaces, coordinate slices, and multipliers}
\label{subsec:framework}

Fix an integer $d\ge2$, and let
$\mathbb D^d=\{z\in\mathbb C^d:|z_j|<1,\ 1\le j\le d\}$.
For $\alpha=(\alpha_1,\ldots,\alpha_d)\in\mathbb N^d$, let
$z^\alpha=z_1^{\alpha_1}\cdots z_d^{\alpha_d}$.

\begin{definition}
\label{def:analytic-weight}
A strictly positive sequence $\rho=(\rho_\alpha)_{\alpha\in\mathbb N^d}$
is called \emph{admissible} if
\begin{equation}\label{eq:admissibility-new}
 \sum_{\alpha\in\mathbb N^d}
 \frac{|z^\alpha|^2}{\rho_\alpha^2}<\infty,
 \qquad z\in\mathbb D^d.
\end{equation}
The associated weighted Hardy space is
\begin{equation}\label{eq:weighted-hardy-new}
 H_\rho^2(\mathbb D^d)=
 \left\{ f(z)=\sum_{\alpha\in\mathbb N^d}a_\alpha z^\alpha:
 \|f\|_\rho^2:=\sum_{\alpha\in\mathbb N^d}
 |a_\alpha|^2\rho_\alpha^2<\infty\right\}.
\end{equation}
\end{definition}

The monomials form a complete orthogonal family, with
$\|z^\alpha\|_\rho=\rho_\alpha$. By Cauchy--Schwarz and
\eqref{eq:admissibility-new}, point evaluations are continuous, so
$H_\rho^2(\mathbb D^d)$ is a Hilbert space of holomorphic functions.
Polynomials are dense.

\begin{proposition}
    For a strictly positive weight $\rho=(\rho_\alpha)_{\alpha\in\mathbb N^d}$,
equip the analytic polynomials with the coefficient norm
\[
  \left\|\sum_{\alpha}a_\alpha z^\alpha\right\|_\rho^2
  =\sum_{\alpha\in\mathbb N^d}|a_\alpha|^2\rho_\alpha^2,
\]
and let $\mathcal P_\rho$ denote their Hilbert space completion.
For $w\in\mathbb D^d$, define $E_wp=p(w)$ on polynomials. The
following statements are equivalent:
\begin{enumerate}
  \item[(i)] $\rho$ is admissible, that is,
  $\sum_{\alpha\in\mathbb N^d}|w^\alpha|^2/\rho_\alpha^2<\infty$
  for every $w\in\mathbb D^d$.
  \item[(ii)] For every $w\in\mathbb D^d$, $E_w$ extends to a bounded
  linear functional on $\mathcal P_\rho$.
  \item[(iii)] $\displaystyle
    \liminf_{|\alpha|\to\infty}\rho_\alpha^{1/|\alpha|}\geq 1$,
  where $|\alpha|=\alpha_1+\cdots+\alpha_d$ and the lower limit is
  taken over all multi-indices whose total degree tends to infinity.
\end{enumerate}
When these conditions hold, the coefficient series of every element of
$\mathcal P_\rho$ converges absolutely and uniformly on compact subsets
of $\mathbb D^d$, and
\[
  \|E_w\|^2=\sum_{\alpha\in\mathbb N^d}
    \frac{|w^\alpha|^2}{\rho_\alpha^2},
  \qquad w\in\mathbb D^d.
\]

\end{proposition}

\begin{proof}
Fix $w\in\mathbb D^d$ and write
$S(w)=\sum_\alpha |w^\alpha|^2/\rho_\alpha^2$.
If $S(w)<\infty$, then Cauchy--Schwarz gives
$|p(w)|\leq S(w)^{1/2}\|p\|_\rho$ for every polynomial $p$.
Density yields a unique bounded extension with
$\|E_w\|\leq S(w)^{1/2}$.
Conversely, if $E_w$ has a bounded extension, take
\[
  p_N(z)=\sum_{|\alpha|\leq N}
     \frac{\overline{w^\alpha}}{\rho_\alpha^2}\,z^\alpha,
  \qquad
  S_N(w)=\sum_{|\alpha|\leq N}\frac{|w^\alpha|^2}{\rho_\alpha^2}.
\]
Since $p_N(w)=S_N(w)=\|p_N\|_\rho^2>0$, boundedness gives
$S_N(w)^{1/2}\leq \|E_w\|$. Letting $N\to\infty$ proves
$S(w)\leq \|E_w\|^2$. This establishes (i)$\Leftrightarrow$(ii)
and the norm identity.

To prove (i)$\Rightarrow$(iii), fix $0<r<1$ and put
$Q_r=S((r,\ldots,r))<\infty$. Positivity of the summands gives
$r^{2|\alpha|}/\rho_\alpha^2\leq Q_r$, hence
\[
  \rho_\alpha^{1/|\alpha|}
  \geq r\,Q_r^{-1/(2|\alpha|)}
  \qquad (|\alpha|\geq 1).
\]
Taking the lower limit and then letting $r\uparrow 1$ proves (iii).

For (iii)$\Rightarrow$(i), fix $0<r<1$ and choose $r<t<1$.
By (iii), there is an integer $N\geq 1$ such that
$\rho_\alpha\geq t^{|\alpha|}$ whenever $|\alpha|\geq N$.
For every $w$ with $\max_j|w_j|\leq r$,
\[
  \sum_{|\alpha|\geq N}\frac{|w^\alpha|^2}{\rho_\alpha^2}
  \leq \sum_{\alpha\in\mathbb N^d}(r/t)^{2|\alpha|}
  =\bigl(1-(r/t)^2\bigr)^{-d}.
\]
The terms with $|\alpha|<N$ are uniformly bounded in sum on the
same closed polydisc, so $S(w)$ is bounded there by some $C_r<\infty$.

Finally, $\mathcal P_\rho$ is identified with the space of coefficient
sequences $(a_\alpha)$ satisfying
$\sum_\alpha |a_\alpha|^2\rho_\alpha^2<\infty$, since finitely supported
sequences are dense in this weighted $\ell^2$ space.
For any such sequence, Cauchy--Schwarz gives
\[
  \sup_{\max_j|w_j|\leq r}\sum_{|\alpha|>M}|a_\alpha w^\alpha|
  \leq C_r^{1/2}
      \left(\sum_{|\alpha|>M}|a_\alpha|^2\rho_\alpha^2\right)^{1/2}
  \longrightarrow 0
  \qquad (M\to\infty).
\]
Every compact subset of $\mathbb D^d$ lies in such a closed polydisc.
Thus the series defines a holomorphic function whose Taylor coefficients
are $(a_\alpha)$, by local uniform convergence of its polynomial
partial sums and the Cauchy integral formula. The realization is therefore
injective. Evaluating the partial sums and passing to the limit shows that
the bounded extension of $E_w$ is evaluation of this function at $w$.
\end{proof}

For a fixed coordinate $j$ and a multi-index
$\alpha\in\mathbb N^d_0$, denote by
$\widehat\alpha[j:n]$ the multi-index obtained by replacing the $j$-th position of \(\alpha\) by \(n\). Put
\begin{equation}\label{eq:slices-new}
 \mathcal H_{j,\alpha}
 =\overline{\operatorname{span}}\big\{
 z^{\widehat\alpha[j:n]}:n\ge0\big\},\qquad
 \beta_{j,\alpha}(n)=\rho_{\widehat\alpha[j:n]}.
\end{equation}
For each fixed $j$ there is an orthogonal decomposition
\begin{equation}\label{eq:direct-sum-new}
 H_\rho^2(\mathbb D^d)
 =\bigoplus_{\widehat\alpha[j;0]}
 \mathcal H_{j,\alpha}.
\end{equation}
The map
\[
 U_{j,\alpha}g(z)
 =z^{\widehat\alpha[j:0]}g(z_j)
\]
is a unitary isomorphism from the one-variable coefficient space
$H^2(\beta_{j,\widehat\alpha})$, with squared norm
$\sum_{n\ge0}|b_n|^2\beta_{j,\alpha}(n)^2$,
onto $\mathcal H_{j,\alpha}$.
For $a\in(0,1)$ set
\[
 T_a(\zeta)=\frac{a+\zeta}{1+a\zeta},\qquad
 \Psi_{j,a}(z)=(z_1,\ldots,z_{j-1},T_a(z_j),z_{j+1},\ldots,z_d).
\]
The slice is invariant under $C_{\Psi_{j,a}}$, and
\begin{equation}\label{eq:intertwining-slices-new}
 C_{\Psi_{j,a}}U_{j,\alpha}
 =U_{j,\alpha}C_{T_a}.
\end{equation}
In particular, whenever $C_{\Psi_{j,a}}$ is bounded, the norm of its
restriction to each slice is bounded by the same global operator norm,
independently of $\widehat\alpha$. This uniformity is crucial in the
necessity argument.

The coordinate multiplication operators are denoted by
$M_{z_j}f=z_jf$. Since the normalized monomials are an orthonormal basis,
\begin{equation}\label{def:BM}
 \|M_{z_j}\|=
 \sup_{\alpha\in\mathbb N^d}
 \frac{\rho_{\alpha+e_j}}{\rho_\alpha},
\end{equation}
where the right-hand side may be infinite.

\begin{definition}
Let $\rho=(\rho_\alpha)_{\alpha\in\mathbb N^d}$ be an admissible
weight on $\mathbb D^d$. We say that $\rho$ satisfies \textit{Bounded multiplier hypothesis} \textup{(BM)}
if, for every $1\le j\le d$, the coordinate multiplication operator
$M_{z_j}$, defined on the polynomials by $M_{z_j}p=z_jp$, extends
to a bounded operator on $H_\rho^2(\mathbb D^d)$. Equivalently,
\[
  \max_{1\le j\le d}\;
  \sup_{\alpha\in\mathbb N^d}
  \frac{\rho_{\alpha+e_j}^{\,2}}{\rho_\alpha^{\,2}}
  <\infty,
\]
where $e_j$ is the $j$-th standard coordinate vector.
\end{definition}

\begin{remark}
    This assumption is also natural from the perspective of weak homogeneity:
    only a tuple of bounded coordinate multiplication operators can be considered
    within the usual joint-similarity framework. 
\end{remark}

\subsection{Uniform comparability and equivalent weight models}
\label{subsec:comparability-new}

\begin{definition}
\label{def:comparable-new}
Two positive weights $\rho$ and $\eta$ are \emph{uniformly comparable},
written $\rho\asymp\eta$, if there are constants $0<c\le C<\infty$
such that
\begin{equation}\label{eq:comparability-new}
 c\le\frac{\eta_\alpha}{\rho_\alpha}\le C,
 \qquad \alpha\in\mathbb N^d.
\end{equation}
\end{definition}

Under \eqref{eq:comparability-new}, the identity on analytic functions
is an isomorphism between $H_\rho^2(\mathbb D^d)$ and
$H_\eta^2(\mathbb D^d)$, with
\begin{equation}\label{eq:norm-equivalence-new}
 c\|f\|_\rho\le\|f\|_\eta\le C\|f\|_\rho.
\end{equation}
In particular, the boundedness of a fixed composition operator,
of a coordinate multiplication operator, and of coordinate permutation
operators is unchanged by a uniformly comparable replacement of the weight.
The same is true of the slow-oscillation property defined below, although
the polynomial-growth condition itself need not be preserved under an
arbitrary comparable change of weight.

\subsection{Polynomial-growth weights: the sufficient-condition framework}
\label{subsec:MPG-new}

\begin{definition}
\label{def:MPG}
For $\alpha\in\mathbb N^d$ and $1\le j\le d$, set
$w_{\alpha,j}=\rho_{\alpha+e_j}/\rho_\alpha$.
The weight $\rho$ satisfies \textit{Multi-parameter polynomial growth} (MPG) if
\begin{equation}\label{eq:MPG-new}
 M_\rho:=\sup_{\alpha\in\mathbb N^d}
 \sup_{1\le j\le d}(\alpha_j+1)
 \left|\log w_{\alpha,j}\right|<\infty.
\end{equation}
\end{definition}

The logarithmic formulation has the following equivalent description,
which makes explicit a feature particular to the multi-parameter setting.

\begin{proposition}
\label{prop:MPG-equivalent-new}
The condition \condMPG{} is equivalent to the conjunction of
\begin{equation}\label{eq:MPG-diff-new}
 \sup_{\alpha,j}(\alpha_j+1)|w_{\alpha,j}-1|<\infty
\end{equation}
and
\begin{equation}\label{eq:MPG-lower-new}
 \inf_{\alpha,j}w_{\alpha,j}>0.
\end{equation}
\end{proposition}
\begin{proof}
If \condMPG{} holds, then
$|\log w_{\alpha,j}|\le M_\rho/(\alpha_j+1)$.
Thus $w_{\alpha,j}\ge e^{-M_\rho}$, and
$|e^t-1|\le e^{|t|}|t|$ gives \eqref{eq:MPG-diff-new}.
Conversely, let the bound in \eqref{eq:MPG-diff-new} be $K$ and let
$w_{\alpha,j}\ge\delta>0$. Then
$\delta\le w_{\alpha,j}\le1+K$. Since $\log$ is Lipschitz on
this compact interval together with $1$,
$|\log w_{\alpha,j}|\le C_{\delta,K}|w_{\alpha,j}-1|$.
Multiplication by $\alpha_j+1$ proves \condMPG{}.
\end{proof}

\begin{remark}
\label{rem:MPG-zero-new}
In one variable, only finitely many ratios involve bounded degree. In
several variables, there are infinitely many edges with $\alpha_j=0$
because the remaining indices vary freely. Therefore the positive lower
bound in \eqref{eq:MPG-lower-new} cannot simply be discarded.
\end{remark}

\subsection{Coordinate permutations and symmetric representatives}
\label{subsec:CPB-new}

Let $S_d$ be the symmetric group. With the conventions

\begin{equation}\label{eq:perm-conventions-new}
 (\sigma\cdot\alpha)_j=\alpha_{\sigma^{-1}(j)},
 \qquad P_\sigma(z)=(z_{\sigma(1)},\ldots,z_{\sigma(d)}),
\end{equation}
we have $C_{P_\sigma}z^\alpha=z^{\sigma\cdot\alpha}$.
Every automorphism of $\mathbb D^d$ is a composition of a coordinate
permutation with coordinate-wise disc automorphisms; see
\cite{Rudin1969}. The permutation component motivates the next condition.

\begin{definition}
\label{def:CPB}
The weight $\rho$ satisfies \textit{Coordinate permutation boundedness} (\emph{CPB}) if
$C_{P_\sigma}\in\mathcal B(H_\rho^2(\mathbb D^d))$
for every $\sigma\in S_d$.
A weight $\eta$ is \emph{strictly permutation-invariant} if
$\eta_{\sigma\cdot\alpha}=\eta_\alpha$ for every $\sigma,\alpha$.
\end{definition}

\begin{proposition}
\label{prop:CPB-character-new}
The following statements are equivalent:
\begin{enumerate}
\item[(i)] $\rho$ satisfies \condCPB{};
\item[(ii)]there is $P\ge1$ such that
\begin{equation}\label{eq:CPB-ratio-new}
 P^{-1}\le\frac{\rho_{\sigma\cdot\alpha}}{\rho_\alpha}\le P,
 \qquad\sigma\in S_d,\ \alpha\in\mathbb N^d;
\end{equation}
\item[(iii)]there exists a strictly permutation-invariant positive weight
$\widehat\rho$ such that $\widehat\rho\asymp\rho$.
\end{enumerate}
When (ii) holds, one may take
\begin{equation}\label{eq:symmetrization-new}
 \widehat\rho_\alpha
 =\exp\left(\frac1{d!}\sum_{\sigma\in S_d}
 \log\rho_{\sigma\cdot\alpha}\right),
\end{equation}
and then $P^{-1}\le\widehat\rho_\alpha/\rho_\alpha\le P$.
\end{proposition}
\begin{proof}
Since $\|C_{P_\sigma}z^\alpha\|_\rho=\rho_{\sigma\cdot\alpha}$,
boundedness of $C_{P_\sigma}$ gives the upper bound in
\eqref{eq:CPB-ratio-new}; its inverse permutation gives the lower bound.
The finiteness of $S_d$ makes the constants uniform. Conversely,
\eqref{eq:CPB-ratio-new} bounds $C_{P_\sigma}$ on the orthogonal
monomial basis and hence on the whole space.

Now put $u_\alpha=\log\rho_\alpha$ and
$G_\alpha=d!^{-1}\sum_\sigma u_{\sigma\cdot\alpha}$.
For any $\tau\in S_d$, the reindexing $\gamma=\sigma\tau$ gives
$G_{\tau\cdot\alpha}=G_\alpha$, and
$|G_\alpha-u_\alpha|\le\log P$ follows from
\eqref{eq:CPB-ratio-new}. Thus \eqref{eq:symmetrization-new} has the
asserted properties. Finally, if $\widehat\rho\asymp\rho$ and is strictly
invariant, factoring $\rho_{\sigma\cdot\alpha}/\rho_\alpha$
through $\widehat\rho$ proves \eqref{eq:CPB-ratio-new}.
\end{proof}


\subsection{Slow oscillation weights: the necessary-condition framework }
\label{subsec:MSO-new}

The necessity argument, which starts from bounded automorphism-induced
composition operators, leads to a weaker-looking but more flexible
condition than \condMPG{}.

\begin{definition} 
\label{def:MSO}
We say that $\rho$ satisfies the \textit{Multi-parameter slow oscillation condition}(\emph{MSO}) if there exists $A\ge1$
such that, for each $j$, every $\widehat\alpha$, and all
$p,q\in\mathbb N$ with
\begin{equation}\label{eq:MSO-scale-new}
 \frac12\le\frac{p+1}{q+1}\le2,
\end{equation}
one has
\begin{equation}\label{eq:MSO-condition-new}
 A^{-1}\le
 \frac{\rho_{\widehat\alpha[j:p]}}
 {\rho_{\widehat\alpha[j:q]}}
 \le A.
\end{equation}
The constant $A$ must be independent of the coordinate direction,
the slice, and both indices.
\end{definition}

\begin{remark}\label{def:MSOr}
Let \textup{(MSO}$_R$\textup{)} denote the condition obtained by
replacing $1/2\leq (p+1)/(q+1)\leq 2$ in \condMSO{} by
$R^{-1}\leq (p+1)/(q+1)\leq R$, for a fixed $R>1$.
The weight comparison constant may depend on $R$, but must remain
uniform in the coordinate, the slice, and the indices.

For every fixed $R\geq 2$, $\condMSOr{}$ is equivalent
to \condMSO{}. Indeed, assume \condMSO{} holds with constant
$A$ and, by symmetry, suppose that $p\geq q$. Join $q+1$ to $p+1$
by the integer chain
\[
  x_0=q+1,\qquad x_{k+1}=\min\{2x_k,p+1\}.
\]
If $p+1\leq R(q+1)$, the chain reaches $p+1$ in at most
$\lceil\log_2 R\rceil$ steps. Each step compares the indices
$x_k-1$ and $x_{k+1}-1$ on the same slice, so multiplication of
the successive weight ratios gives the constant
$A_R=A^{\lceil\log_2 R\rceil}$. The reverse implication follows
from inclusion of the comparison ranges.

The restriction $R\geq 2$ matters when the zero index is included.
For $1<R<2$, the ratio condition cannot compare $0$ with any
positive index, since $(p+1)/(0+1)\geq 2$ for $p\geq 1$.
Thus, for $3/2\leq R<2$, one recovers full \condMSO{}
from $\condMSOr{}$ precisely by requiring the
ratios $\rho_{\widehat{\alpha}[j:1]}/\rho_{\widehat{\alpha}[j:0]}$
to be uniformly bounded above and away from zero. To see why the
positive indices are already controlled, note that, for integers
$x\geq 2$, $\lfloor 3x/2\rfloor\geq (4/3)x$. Hence any two shifted
positive indices $2\leq x\leq y\leq 2x$ can be joined in at most
three steps of the form $x\mapsto\min\{\lfloor 3x/2\rfloor,y\}$,
each with ratio at most $3/2$. At scale $2$, the only remaining
nontrivial comparisons involving the zero index are between $0$
and $1$.
\end{remark}

\subsection{Main results }
\label{subsec:main-results-new}
We first state the main characterization. Under \condBM{}, boundedness of all
automorphism-induced composition operators can be described either by
conditions on the original weight or by the existence of a symmetric
representative with more regular adjacent weight ratios.

\begin{maintheorem}
    \namedtheoremlabel{thm:main-new}{Main Theorem}
    Let $\rho$ be an admissible positive weight satisfying the standing
    multiplier hypothesis \condBM{}. Then the following are equivalent:
    \begin{enumerate}
    \item every $\Phi\in\operatorname{Aut}(\mathbb D^d)$ induces a bounded
    composition operator $C_\Phi$ on $H_\rho^2(\mathbb D^d)$;
    \item $\rho$ satisfies \condMSO{} and \condCPB{};
    \item there exists a strictly permutation-invariant \text{\condMPG} weight \(\eta\) such that $\eta\asymp\rho$.
    \end{enumerate}
\end{maintheorem}

\begin{remark}
    In one variable, Chen, Fan, and Hou~\cite{ChenFanHou} showed that
    every disc automorphism induces a bounded composition operator on a
    weighted Hardy space if and only if its weight sequence is equivalent
    to one of polynomial growth.
\end{remark}

We present the ingredients of the proof in the order in which they are developed in Sections~2--4: sufficiency, necessity, and regularization. These steps establish \textup{(3)}\(\Rightarrow\)\textup{(1)},
\textup{(1)}\(\Rightarrow\)\textup{(2)}, and
\textup{(2)}\(\Rightarrow\)\textup{(3)}, respectively. Then we give some applications of this characterization.

\medskip
\noindent\textit{Sufficiency.}
Section~2 separates the coordinatewise disc automorphisms from the
coordinate permutations. The \condMPG{} condition gives uniform
bounds for the one-variable composition operators across all slices,
and \condCPB{} controls the permutation part.

\begin{theoremA}
\namedtheoremlabel{thm:suff-new}{A}
If $\rho$ satisfies \condMPG{} and \condCPB{}, then
\begin{equation}\label{eq:all-aut-new}
 C_\Phi\in\mathcal B(H_\rho^2(\mathbb D^d))
 \qquad\text{for every }\Phi\in\operatorname{Aut}(\mathbb D^d).
\end{equation}
Every such $C_\Phi$ is boundedly invertible, with inverse
$C_{\Phi^{-1}}$.
\end{theoremA}

\medskip
\noindent\textit{Necessity.}
Section~3 uses estimates for the Taylor coefficients of powers of
one-variable automorphisms to control comparisons between positive
degrees. At the first edge of a slice, testing an automorphism with a
nonzero constant term on the degree-one monomial bounds the degree-zero
weight by a uniform multiple of the degree-one weight. The reverse
comparison is the one-sided hypothesis in the following theorem.

\begin{theoremB} 
\namedtheoremlabel{thm:mso}{B}
Assume:
\begin{enumerate}
    \item[(i)] For every \(\Phi \in \text{Aut}(\mathbb{D}^d)\), the composition operator \(C_\Phi f = f \circ \Phi\) is bounded on \(H_{\rho}^2(\mathbb{D}^d)\);
    \item[(ii)] There exists \(L < \infty\) such that
    \begin{equation}\label{eq:one side comparable}
    \sup_{1 \le j \le d} \sup_{\alpha \in \mathbb{N}^{d}} \frac{\rho_{\widehat{\alpha}[j:1]}}{\rho_{\widehat{\alpha}[j:0]}} \le L. 
    \end{equation}
\end{enumerate}
Then \(\rho\) satisfies the multi-parameter slowly oscillating condition \condMSO{}, i.e. there exists \(A \ge 1\) such that for all \(j, \alpha\) and \(p, q \in \mathbb{N}\), as long as
\begin{equation}
\frac{1}{2} \le \frac{p+1}{q+1} \le 2, \label{msoscale}
\end{equation}
we have
\begin{equation}
A^{-1} \le \frac{\rho_{\alpha[j:p]}}{\rho_{\alpha[j:q]}} \le A. \label{msobound}
\end{equation}
The constant \(A\) does not depend on \(j, \alpha, p, q\).
\end{theoremB}

The bidisc example in Section~3 shows that
(\ref{eq:one side comparable}) does not follow from boundedness of all
automorphism-induced composition operators alone. Under \condBM{},
however, (\ref{eq:one side comparable}) follows from the coordinate
multiplier norm formula. Coordinate permutations are themselves
automorphisms, so their bounded action also follows from
(\ref{eq:all-aut-new}).

\begin{theoremC}
\namedtheoremlabel{thm:necessity-new}{C}
Assume \condBM{} and suppose that \eqref{eq:all-aut-new} holds.
Then $\rho$ satisfies \condMSO{} and \condCPB{}.
\end{theoremC}

\medskip
\noindent\textit{Regularization.}
Section~4 shows that \condMSO{} is precisely the condition that
allows one to replace the weight by a uniformly comparable
\condMPG{} weight.

\begin{theoremD}
\namedtheoremlabel{thm:regularization-new}{D}
An admissible positive weight $\rho$ satisfies \condMSO{} if and only
if there exists an admissible positive weight $\eta$ satisfying
\condMPG{} such that $\eta\asymp\rho$.
\end{theoremD}

The construction uses dyadic logarithmic coordinates and multilinear
interpolation. Starting with \(u_\alpha=\log\rho_\alpha\), let \(t(\alpha)=(\log_2(\alpha_1+1),\ldots,\log_2(\alpha_d+1))\) and define
\[
q(k)=(2^{k_1}-1,\ldots,2^{k_d}-1),\qquad V(k)=u_{q(k)}.
\]

The \condMSO{} condition controls adjacent increments of \(V\). Its
multilinear interpolant \(F\) is Lipschitz in each coordinate, and
\(\eta_\alpha=\exp(F(t(\alpha)))\) is an \condMPG{} weight uniformly
comparable to \(\rho\).

\begin{remark}\label{rem:polydisc-symmetric-representative}
If \(\rho\) also satisfies \condCPB{}, then the representative \(\eta\)
in Theorem~\ref{thm:regularization-new} can be chosen strictly
permutation-invariant:
\[
\eta_{\sigma\cdot\alpha}=\eta_\alpha,
\qquad\sigma\in S_d,\ \alpha\in\mathbb N^d.
\]
Indeed, \condCPB{} passes to uniformly comparable weights, and the
geometric average over coordinate permutations preserves \condMPG{}
and yields a strictly permutation-invariant representative in the same
comparability class.
\end{remark}

\medskip
\noindent\textit{Applications.}
Section~5 applies the characterization to weak homogeneity and to
intertwining relations for coordinatewise finite Blaschke products.

\section{Boundedness from Multi-parameter Polynomial Growth and Permutation Boundedness}
The second author and C. L. Jiang \cite{HouJiang2025} proved the boundedness of composition induced by disc automorphisms on weighted Hardy spaces of polynomial growth.
This section asks under what conditions on $\rho=(\rho_\alpha)_{\alpha\in\mathbb N^d}$ every automorphism of the polydisc induces a boundedly invertible composition operator on the same space.

Two issues arise in higher dimensions.
First, a weight $\rho_\alpha$ may depend jointly on several coordinates.
In the polydisc, fixing the degrees in all but one variable yields a one-variable coefficient space.
Boundedness on each such space implies boundedness of the direct sum only if the estimates are uniform.
Second, a polydisc automorphism may permute the coordinates, sending $z^\alpha$ to $z^{\sigma\cdot\alpha}$.
Multi-parameter polynomial growth \condMPG{} controls adjacent weight ratios along each coordinate, whereas coordinate permutation boundedness \condCPB{} controls the ratio of the norms of these two monomials.
These estimates enter the proof of Theorem
\ref{thm:suff-new}.

 Before presenting the proof of Theorem \ref{thm:suff-new}, we require the following preliminary results.

\begin{proposition}
\label{prop:sym-MPG-new}
Let $\widehat\rho$ be given by \eqref{eq:symmetrization-new} for
an arbitrary positive weight $\rho$. If $\rho$ satisfies \condMPG{},
then $\widehat\rho$ satisfies \condMPG{}, and
$M_{\widehat\rho}\le M_\rho$. This preservation statement does not
require \condCPB{}.
\end{proposition}
\begin{proof}
Using $\sigma\cdot(\alpha+e_j)=\sigma\cdot\alpha+e_{\sigma(j)}$
and $(\sigma\cdot\alpha)_{\sigma(j)}=\alpha_j$, we obtain
\[
 \begin{aligned}
 \left|\log\frac{\widehat\rho_{\alpha+e_j}}
 {\widehat\rho_\alpha}\right|
 &\le\frac1{d!}\sum_{\sigma\in S_d}
 \left|\log\frac{\rho_{\sigma\cdot\alpha+e_{\sigma(j)}}}
 {\rho_{\sigma\cdot\alpha}}\right|\\
 &\le\frac{M_\rho}{\alpha_j+1}.
 \end{aligned}
\]
Multiply by $\alpha_j+1$ and take the supremum.
\end{proof}
 
 \begin{proposition}\label{proposition5.4}
If $\rho=(\rho_\alpha)_{\alpha\in\mathbb N^d}$ satisfies \condMPG{}, then there exists $N\ge1$ such that
$$\prod\limits_{j=1}^{d}(\alpha_j+1)^{-N}\le\frac{\rho_\alpha}{\rho_{\mathbf 0}}\le\prod\limits_{j=1}^{d}(\alpha_j+1)^N,\quad \alpha\in\mathbb N^d.$$
\end{proposition}
\begin{proof}
By Proposition \ref{prop:MPG-equivalent-new}, we have $$m:=\inf\limits_{\alpha,j}w_{\alpha,j}>0,\ C:=\sup\limits_{\alpha,j}(\alpha_j+1)|w_{\alpha,j}-1|<\infty.$$
Take an integer
$$ N\geq \max\{1,C,C/m\},\qquad q_n=\binom{n+N}{N}.$$
Since
$$ w_{\alpha,j}
\leq 1+\frac{C}{\alpha_j+1},
\qquad
\frac{1}{w_{\alpha,j}}
\leq 1+\frac{C}{m(\alpha_j+1)},$$
for $\epsilon=\pm1$, we have
$$ w_{\alpha,j}^\epsilon
\leq\frac{\alpha_j+N+1}{\alpha_j+1}
=\frac{q_{\alpha_j+1}}{q_{\alpha_j}}.$$
Multiplying along the path from $\mathbf 0$ to $\alpha$, we obtain
$$ \prod_{j=1}^d q_{\alpha_j}^{-1}
\leq\frac{\rho_\alpha}{\rho_{\mathbf 0}}
\leq\prod_{j=1}^d q_{\alpha_j}.$$
It then follows from $q_n\leq(n+1)^N$ that
$$\prod\limits_{j=1}^{d}(\alpha_j+1)^{-N}\le\frac{\rho_\alpha}{\rho_{\mathbf 0}}\le\prod\limits_{j=1}^{d}(\alpha_j+1)^N.$$
\end{proof}

For $\epsilon=\pm1$, define
$$H_\epsilon:=\left\{f(z)=\sum_{\alpha\in\mathbb N^d}f_\alpha z^\alpha:\|f\|_\epsilon^2=\sum_\alpha|f_\alpha|^2\rho_\alpha^{2\epsilon}<\infty\right\}.$$
For convenience, we write $H_+$ and $H_-$ for $H_1$ and $H_{-1}$, respectively.
Thus, $H_+=H^2_\rho(\mathbb D^d)$ and $H_-=H^2_{\rho^{-1}}(\mathbb D^d)$.
The corresponding norms are denoted by $\|\cdot\|_+$ and $\|\cdot\|_-$, respectively.
\begin{lemma}\label{lemma2.3}
Suppose that the weight $\rho=(\rho_\alpha)_{\alpha\in\mathbb N^d}$ satisfies condition  \condMPG{}.
For $N$ given in Proposition \ref{proposition5.4} the following assertions hold for each $1\le j\le d$.
\begin{enumerate}
\item The coordinate multiplication operator 
    $M_{z_j}$ is bounded on $H_\epsilon$, and
	$$\|M_{z_j}^k\|_{H_\epsilon}\le(k+1)^N,\ k\ge0.$$
		
\item If $h(z)=\sum\limits_{k=0}^{\infty}h_kz^k$ is holomorphic on a neighborhood of $\overline{\mathbb D}$, then the function $z\mapsto h(z_j)$ is a multiplier of $H_\epsilon$. 
Moreover, 
$h(M_{z_j})=M_{h(z_j)}=\sum\limits_{k=0}^{\infty}h_kM_{z_j}^k$, where the series converges absolutely in the operator norm.
\end{enumerate}
\end{lemma}
\begin{proof}
A direct calculation shows that, for fixed but arbitrary coordinate $j$,
$$\|M_{z_j}^k\|_{H_\epsilon}
=\sup\limits_{\alpha}\frac{\rho^\epsilon_{\alpha+ke_j}}{\rho^\epsilon_\alpha}
\le\sup\limits_{\alpha}\prod\limits_{r=0}^{k-1}(1+\frac{N}{\alpha_j+r+1})
\le q_k
\le(k+1)^N,\ k\ge0.
$$
It then follows that $\sigma(M_{z_j})\subseteq\overline{\mathbb D}$.
For $h(z)=\sum\limits_{k=0}^{\infty}h_kz^k$ which is analytic on some neighborhood of $\overline{\mathbb D}$, there exist constants $M,n>1$ such that $|h_k|\le Mn^{-k}$.
It follows that, for each $1\le j\le d$,
$$
\|\sum\limits_{k=0}^{\infty}h_kM_{z_j}^k\|_{H_\epsilon}
\le
\sum\limits_{k=0}^{\infty}|h_k|\|M_{z_j}^k\|_{H_\epsilon}
\le\sum\limits_{k=0}^{\infty}|h_k|(k+1)^N
<\infty.$$
Hence the operator series $\sum\limits_{k=0}^{\infty}h_k M_{z_j}^k$ converges absolutely in the operator norm.
By the holomorphic functional calculus, its sum coincides with $h(M_{z_j})$.
For every $f\in H_\epsilon$ and $w\in\mathbb D^d$, the continuity of the point evaluation functional at $w$ yields that
\[
(h(M_{z_j})f)(w)
=\lim\limits_{m\rightarrow\infty}\left(\sum\limits_{k=0}^{m}h_kM_{z_j}^kf\right)(w)
=\lim\limits_{m\rightarrow\infty}\left(\sum\limits_{k=0}^{m}h_kw_j^k\right)f(w)
=h(w_j)f(w).
\]
Therefore, $h(M_{z_j})=M_{h(z_j)}\in\mathcal B(H_\epsilon)$, completing the proof.
\end{proof}

The following lemma is a generalization of Theorem 7 in \cite{Cowen1990}.
For the sake of completeness, we present the full proof.

\begin{lemma}\label{lemma5.6}
	Let $x_n,y_n>0$ satisfy $$\frac{x_{n+1}}{x_n}\le\frac{y_{n+1}}{y_n},\ n\ge0.$$
	Let $A=(a_{kn})_{k,n\ge0}$ be a lower triangular matrix, i.e., $a_{kn}=0$ for $k<n$.
	If $A$ defines a bounded linear operator on the space $H^2_y$, then it is also bounded on the space $H^2_x$, and
	$$\|A\|_{H^2_x}\le\|A\|_{H^2_y}.$$
\end{lemma}
\begin{proof}
Let $r_n:=\frac{x_n}{y_n}$.
Since $\frac{x_{n+1}}{x_n}\le\frac{y_{n+1}}{y_n}$, we know that $r_n$ is monotonically non-increasing.
Set $t_n:=-\log r_n$; then $t_n$ is monotonically non-decreasing.
In the normalized basis, the two matrix representations of $A$ are
$$(A_{H^2_x})_{kn}=a_{kn}\frac{x_k}{x_n},\ (A_{H^2_y})_{kn}=a_{kn}\frac{y_k}{y_n}.$$
Define $K_{kn}:=e^{-|t_k-t_n|}$.
If $k\ge n$, then $K_{kn}=e^{-t_k+t_n}=\frac{r_k}{r_n}$.
Since $A_{H^2_y}$ is lower triangular, it follows entrywise that
$$(A_{H^2_x})_{kn}=a_{kn}\frac{x_k}{x_n}=a_{kn}\frac{y_kr_k}{y_nr_n}=\frac{r_k}{r_n}\cdot a_{kn}\frac{y_k}{y_n}=K_{kn}\cdot(A_{H^2_y})_{kn}.$$
It shows that $A_{H^2_x}=K\cdot A_{H^2_y}$, where the right-hand side denotes the Hadamard product.
	
We now prove directly that this Hadamard multiplication is a contraction.
Take the unit vectors in $L^2(\mathbb R)$ defined by
$$\xi_n(s):=\sqrt{2}e^{-(t_n-s)}\chi_{(-\infty,t_n]}(s).$$
A direct integration yields
\begin{align*}
    K_{kn}:=\langle \xi_k,\xi_n\rangle_{L^2(\mathbb R)}
        &=\int_{-\infty}^{\infty}\xi_{k}(s)\overline{\xi_n(s)}ds\\
        &=2\int_{-\infty}^{\min\{t_k,t_n\}}e^{-(t_k-s)}e^{-(t_n-s)}ds\\
        &=e^{-|t_k-t_n|}.
\end{align*}
Define the isometry
$$V:\ell^2\rightarrow\ell^2\otimes L^2(\mathbb R),\quad Ve_n=e_n\otimes\xi_n,$$
where $\{e_n\}_{n\ge0}$ is an orthonormal basis for $\ell^2$.
Then for every bounded matrix $A_{H^2_y}$, we have
\begin{align*}
(V^*(A_{H^2_y}\otimes I)V)_{kn}
&=\langle V^*(A_{H^2_y}\otimes I)V e_n,e_k\rangle_{\ell^2}\\
&=\langle (A_{H^2_y}\otimes I)V e_n,Ve_k\rangle_{\ell^2\otimes L^2(\mathbb R)}\\
&=\langle (A_{H^2_y}\otimes I)( e_n\otimes\xi_n),e_k\otimes\xi_k\rangle_{\ell^2\otimes L^2(\mathbb R)}\\
&=\langle\sum\limits_{m=n}^{\infty}(A_{H^2_y})_{mn}e_m\otimes\xi_n,e_k\otimes\xi_k\rangle_{\ell^2\otimes L^2(\mathbb R)}\\
&=\sum\limits_{m=n}^{\infty}(A_{H^2_y})_{mn}\langle e_m,e_k\rangle_{\ell^2}\langle\xi_n,\xi_k\rangle_{L^2(\mathbb R)}\\
&=K_{kn}\cdot(A_{H^2_y})_{kn},
\end{align*}
which shows that $V^*(A_{H^2_y}\otimes I)V=K\cdot A_{H^2_y}=A_{H^2_x}$.
Furthermore, we have
$$\|A_{H^2_x}\|
=\|K\cdot A_{H^2_y}\|
=\|V^*(A_{H^2_y}\otimes I)V\|
\le\|A_{H^2_y}\otimes I\|
=\|A_{H^2_y}\|.$$
This yields the conclusion.
\end{proof}

\begin{lemma}\label{lemma5.7}
Let $B$ be a finite Blaschke product with $B(0)=0$.
Given $N\ge1$ and $q_n=\binom{n+N}{N}$, $n\ge0$, there exists a constant $A(N,B)<\infty$, depending only on $N$ and $B$, such that
$$\|C_B\|_{H^2_q}\le A(N,B).$$
\end{lemma}
\begin{proof}
Define the norm on the classical Hardy space $H^2(\mathbb D)$ by
$$\|f\|_{hs}^2:=\sum\limits_{n=0}^{\infty}(n+1)^{2N}|f_n|^2,\quad f(z)=\sum\limits_{n=0}^{\infty}f_nz^n.$$
This norm is equivalent to the integer-order Hardy-Sobolev norm;
that is, there exist constants $D_1(N,B),D_{2}(N,B)$ such that
$$D_1(N,B)\sum\limits_{r=0}^{N}\|f^{(r)}\|^2_{H^2}\le\|f\|_{hs}^2\le D_{2}(N,B)\sum\limits_{r=0}^{N}\|f^{(r)}\|^2_{H^2}.$$
For any polynomial $p$, by the chain rule for derivatives, for $r\ge1$, we have
$$(p\circ B)^{(r)}=\sum\limits_{l=1}^{r}P_{r,l}(p^{(l)}\circ B),$$
where $P_{r,l}$ are polynomials in $B^\prime,\cdots,B^{(r)}$.
Since a finite Blaschke product is analytic on some neighborhood of the closed unit disc, $K:=\max\limits_{1\le l\le r\le N}\|P_{r,l}\|_\infty<\infty$.
Therefore, combining this with the isometry of the composition operator $C_B$ on $H^2(\mathbb D)$, we obtain
\begin{align*}
\|p\circ B\|^2_{hs}
&\le D_2(N,B)\sum\limits_{r=0}^{N}\|(p\circ B)^{(r)}\|^2_{H^2}\\
&\le D_2(N,B)\left(\|p\|^2_{H^2}+N^2K^2\sum\limits_{r=1}^{N}\|p^{(r)}\|_{H^2}\right)\\
&\le D(N,B)\|p\|^2_{hs},
\end{align*}
where $D(N,B):=\frac{D_2(N,B)}{D_1(N,B)}\max\{1,N^2K^2\}.$
Then, it follows from $\frac{(n+1)^{N}}{N!}\le q_n\le(n+1)^{N}$ that, for any polynomial $p$,
$$\|p\circ B\|^2_{H^2_q}
\le \|p\circ B\|^2_{hs}
\le (N!)^2D(N,B)\|p\|^2_{H^2_q}.$$
Therefore, by the density of polynomials, the above estimate holds for all functions in the space $H^2_q$.
\end{proof}

Together Lemma \ref{lemma5.6} and Lemma \ref{lemma5.7} yield the following proposition.
\begin{proposition}\label{prop2.6}
	Let $B(z)=(B_1(z_1),\cdots,B_d(z_d))$ be a finite Blaschke product with $B_j(0)=0$ for each $1\le j\le d$.
	If $\rho$ satisfies \condMPG{}, then the composition operator $C_{B}$ is bounded on the space $H_\epsilon$.
\end{proposition}
\begin{proof}
Fix the coordinate $j$ and multi-index $\alpha\in\mathbb N^d$.
Let $C_{j,B_j}$ denote the composition operator in the \(j\)-th coordinate only:
$$(C_{j,B_j}f)(z)=f(z_1,\cdots,z_{j-1},B_{j}(z_j),z_{j+1},\cdots,z_d).$$
It then follows that
$\|C_B\|_{H_\epsilon}\le\prod\limits_{j=1}^{d}\|C_{j,B_j}\|_{H_\epsilon}$.
Define $$x_{n}:=\frac{\rho^{\epsilon}_{\widehat \alpha[j:n]}}{\rho^{\epsilon}_{\widehat\alpha[j:0]}},\ n\ge0,\ \epsilon=\pm1.$$
Subsequently, 
$$\frac{x_{n+1}}{x_n}
=\left(w_{\widehat \alpha[j:n],j}\right)^{\epsilon}
\le\frac{q_{n+1}}{q_n}.$$
Since $B_j(0)=0$, the matrix representation of the composition operator $C_{j,B_j}$ under the orthogonal basis $\{z^{\widehat\alpha[j:n]}\}_{n\ge0}$ is lower triangular.
Lemma \ref{lemma5.6} and \ref{lemma5.7} thus yield that there exists $N\ge1$ and constant $A(N,B_j)$ such that 
$$\|C_{j,B_j}\|_{H^2_x}\le A(N,B_j).$$
Moreover, for $f(z)=\sum\limits_{n=0}^{\infty}\widehat f(n)z^{\widehat\alpha[j:n]}\in (H_\epsilon)_{i,\alpha}:=\overline{\operatorname{span}}\{z^{\widehat\alpha[j:n]}:n\ge0\}$,
$$\|f\|_{(H_\epsilon)_{j,\alpha}}^2
=\sum\limits_{n=0}^{\infty}|\widehat f(n)|^2\rho^{2\epsilon}_{\widehat\alpha[j:n]}
=\sum\limits_{n=0}^{\infty}|\widehat f(n)|^2\frac{\rho^{2\epsilon}_{\widehat\alpha[j:n]}}{\rho^{2\epsilon}_{\widehat\alpha[j:0]}}\rho^{2\epsilon}_{\widehat\alpha[j:0]}
=\rho^{2\epsilon}_{\widehat\alpha[j:0]}\|f\|^2_{H^2_x}.$$
This implies that $\|C_{j,B_j}\|_{(H_\epsilon)_{j,\alpha}}
=\|C_{j,B_j}\|_{H^2_x}\le A(N,B_j)$.
Combining with the orthogonal direct sum $H_\epsilon
=\bigoplus\limits_{\widehat\alpha[j:0]}
(H_\epsilon)_{j,\alpha}$ , we have
$$\|C_{j,B_j}\|_{H_\epsilon}
=\sup\limits_{\widehat\alpha[j:0]}
\|C_{j,B_j}\|_{(H_\epsilon)_{j,\alpha}}
\le A(N,B_j)<\infty.$$
Furthermore,
$$\|C_B\|_{H_\epsilon}
\le\prod\limits_{j=1}^{d}\|C_{j,B_j}\|_{H_\epsilon}
\le\prod\limits_{j=1}^{d}A(N,B_j)<\infty.$$
\end{proof}

Fix $a=(a_1,\ldots,a_d)\in\mathbb D^d$, and define
$$\varphi_j(z)=\frac{a_j-z}{1-\overline{a_j}z},\qquad B_j(z)=z\varphi_j(z),\qquad s_j=\sqrt{1-|a_j|^2}.$$
Let
$$ \varphi(z)=(\varphi_1(z_1),\ldots,\varphi_d(z_d)),\qquad 
B(z)=(B_1(z_1),\ldots,B_d(z_d)).$$
A direct calculation yields
$$ \varphi\circ\varphi=\operatorname{id},\qquad B\circ\varphi=B.$$
Define
$$ e_{j,0}(z)=1,\qquad e_{j,1}(z)=\frac{s_jz}{1-\overline{a_j}z}.$$
For $\delta\in\{0,1\}^d$, define
$$E_\delta(z)=\prod_{j=1}^d e_{j,\delta_j}(z_j),\qquad  B(z)^\alpha=\prod_{j=1}^d B_j(z_j)^{\alpha_j}.$$
    
\begin{lemma}\label{lemma5.9}
The family of functions
$$\left\{ E_\delta(z) B(z)^\alpha: \delta\in\{0,1\}^d,\ \alpha\in\mathbb N^d\right\}$$
forms an orthonormal basis for the classical space $H^2(\mathbb D^d)$.
\end{lemma}
\begin{proof}
Fix the index $j$ and denote $K_{B_j}=H^2\ominus B_jH^2$.
Observe that
$$H^2=(H^2\ominus zH^2)\oplus zH^2,\quad zH^2=z(H^2\ominus\varphi_j H^2)\oplus z\varphi_jH^2.$$
Therefore, we obtain
$$K_{B_j}=(H^2\ominus zH^2)\oplus z(H^2\ominus\varphi_jH^2).$$
Let $S=M_z$ be the classical unilateral shift.
Since $I-\overline a_jS$ is invertible, we have $\operatorname{ran}M_{\varphi_j}=\operatorname{ran}(a_jI-S)$.
Also, for any $f\in H^2(\mathbb D)$,
$$\|(S-a_jI)f\|=\|Sf-a_jf\|\geq\|Sf\|-|a_j|\|f\|=\|f\|-|a_j|\|f\|=(1-|a_j|)\|f\|,$$
so the range $\operatorname{ran}(a_jI-S)$ is closed.
Its orthogonal complement is
$$\ker(S^*-\overline a_jI)=\operatorname{span}\{(1-\overline {a_j}z)^{-1}\},\quad \|\frac{1}{1-\overline a_jz}\|_{H^2}=s_j^{-1}.$$
Since $(H^2\ominus zH^2)$ is the space of constant functions, it follows that $\{e_{j,0},e_{j,1}\}$ is an orthonormal basis for $K_{B_j}$.
Thus, through the iterated decomposition $H^2=K_{B_j}\oplus B_jH^2$, we get
$$H^2(\mathbb D)=\bigoplus_{n\geq0}B_j^nK_{B_j}.$$
Consequently, $\{e_{j,\delta} B_j^n:\delta=0,1,\ n\geq0\}$ is an orthonormal basis for $H^2(\mathbb D)$.
Therefore, for the space $H^2(\mathbb D^d)=\bigotimes_{j=1}^dH^2(\mathbb D)$, taking the tensor product of the above one-variable orthonormal basis yields the conclusion.
\end{proof}

Let
$$\mathcal E_\epsilon:=\bigoplus_{\delta\in\{0,1\}^d}H_\epsilon,\quad \epsilon=\pm1.$$
Similarly, we write $\mathcal E_+$ and $\mathcal E_-$ for $\mathcal E_1$ and $\mathcal E_{-1}$, respectively.
The corresponding norms are denoted by $\|\cdot\|_{\mathcal E_+}$ and $\|\cdot\|_{\mathcal E_-}$, respectively.
Define
$$W_\epsilon:\mathcal E_\epsilon\rightarrow H_\epsilon,\qquad W_\epsilon((f_\delta)_\delta):=\sum_{\delta\in\{0,1\}^d}E_\delta\cdot(f_\delta\circ B).$$
Then the above Lemma \ref{lemma5.9} shows that $W_0:\bigoplus\limits_{\delta\in\{0,1\}^d}H^2(\mathbb D^d)\rightarrow H^2(\mathbb D^d)$ is unitary.

\begin{proposition}\label{proposition2.8}
Suppose that $\rho$ satisfies \condMPG{}.
Then the operator $W_+$ is bounded and invertible.
\end{proposition}
\begin{proof}
By Lemma \ref{lemma2.3}, each $e_{j,1}$ determines a bounded multiplication operator on $H_\epsilon$.
Consequently, 
$$\sum\limits_{\delta\in\{0,1\}^d}\|E_\delta(M_z)\|^2_{H_\epsilon}
\le\sum\limits_{\delta\in\{0,1\}^d}\prod\limits_{j=1}^{d}\|M_{e_{j,\delta_j}(z_j)}\|^2_{H_\epsilon}
\le\prod\limits_{j=1}^{d}(1+h_j^2),$$
where $h_j:=s_j\sum\limits_{k=0}^{\infty}|a_j|^k(k+2)^N$.
By the Cauchy-Schwarz inequality,
\begin{align*}
\|W_\epsilon((f_\delta)_\delta)\|_\epsilon
&=\|\sum\limits_{\delta\in\{0,1\}^d}M_{E_\delta}C_{B}(f_\delta)\|_\epsilon\\
&\le\|C_{B}\|_{H_\epsilon}\sum\limits_{\delta\in\{0,1\}^d}\|M_{E_\delta}\|_{H_\epsilon}\|f_\delta\|_\epsilon\\
&\le\|C_{B}\|_{H_\epsilon}\left(\sum\limits_{\delta\in\{0,1\}^d}\|M_{E_\delta}\|_{H_\epsilon}^2\right)^{\frac{1}{2}}\cdot\left(\sum\limits_{\delta\in\{0,1\}^d}\|f_\delta\|_\epsilon^2\right)^{\frac{1}{2}}.
\end{align*}
Hence,
$$\|W_\epsilon\|\le \|C_B\|_{H_\epsilon}\prod\limits_{j=1}^{d}\sqrt{1+h_j^2}<\infty.$$

Next, we prove that the operator $W_+$ is invertible.
Define the coefficient pairing
$$[f,g]_0:=\sum\limits_{\alpha\in\mathbb N^d}f_\alpha\overline g_\alpha,\quad  f=\sum\limits_{\alpha\in\mathbb N^d}f_\alpha z^\alpha\in H_+,\ g=\sum\limits_{\alpha\in\mathbb N^d}g_\alpha z^\alpha\in H_-.$$
From the Cauchy-Schwarz inequality,
$$|\sum\limits_{\alpha\in\mathbb N^d}f_\alpha\overline g_\alpha|
\le\left(\sum\limits_{\alpha\in\mathbb N^d}|f_\alpha|^2\rho_\alpha^2\right)^{\frac{1}{2}}\left(\sum\limits_{\alpha\in\mathbb N^d}|g_\alpha|^2\rho_\alpha^{-2}\right)^{\frac{1}{2}}
=\|f\|_+\cdot\|g\|_-.$$
Consequently, the series in the above definition is absolutely convergent, and
$$|[f,g]_0|\le\|f\|_+\|g\|_-,\quad \|f\|_+=\sup\limits_{\|g\|_-\le1}|[f,g]_0|.$$
Furthermore, for $F=(f_\delta)_\delta\in\mathcal E_+$ and $G=(g_\delta)_\delta\in\mathcal E_-$, we define
$[F,G]_0:=\sum\limits_{\delta\in\{0,1\}^d}[f_\delta,g_\delta]_0.$
Observe that
\begin{small}
\begin{equation*}
|[F,G]_0|
\le\sum\limits_{\delta\in\{0,1\}^d}\|f_\delta\|_+\|g_\delta\|_-
\le\left(\sum\limits_{\delta\in\{0,1\}^d}\|f_\delta\|_+^2\right)^{\frac{1}{2}}\left(\sum\limits_{\delta\in\{0,1\}^d}\|g_\delta\|_-^2\right)^{\frac{1}{2}}
=\|F\|_{\mathcal E_+}\|G\|_{\mathcal E_-},
\end{equation*}
\end{small}
and $\|F\|_{\mathcal E_+}=\sup\limits_{\|G\|_{\mathcal E_-}\le1}|[F,G]_0|$.
For an arbitrary $f\in H_+$, the map $\Phi_f(G):=[f,W_-G]_0$ is a bounded conjugate-linear functional on $\mathcal E_-$.
Thus, by the Riesz representation theorem, there exists $H_f=(h_{f,\delta})_\delta\in\mathcal E_-$ such that
for every $G=(g_\delta)_\delta\in\mathcal E_-$,
$$[f,W_-G]_0
=\langle H_f,G\rangle_{\mathcal E_-}
=\sum\limits_{\delta\in\{0,1\}^d}\langle h_{f,\delta},g_\delta\rangle_{H_-}
=\sum\limits_{\delta\in\{0,1\}^d}\sum\limits_{\alpha\in\mathbb N^d}h_{f,\delta,\alpha}\overline{g_{\delta,\alpha}}\rho_\alpha^{-2}.$$
Setting  $\tilde{h}_{f,\delta}:=\sum\limits_{\alpha\in\mathbb N^d}h_{f,\delta,\alpha}\rho_\alpha^{-2}z^\alpha$ and $\tilde{H}_f:=(\tilde{h}_{f,\delta})_\delta$, we obtain
$$\|\tilde{h}_{f,\delta}\|^2_{+}
=\sum\limits_{\alpha\in\mathbb N^d}|h_{f,\delta,\alpha}|^2\rho_\alpha^{-4}\rho_\alpha^2
=\|h_{f,\delta}\|^2_{-},\qquad
\|\tilde{H}_f\|^2_{\mathcal E_+}
=\sum\limits_{\delta\in\{0,1\}^d}\|\tilde{h}_{f,\delta}\|^2_{+}
=\|H_f\|_{\mathcal E_-}^2,$$
and
$[\tilde{H}_f,G]_0
=\sum\limits_{\delta\in\{0,1\}^d}[\tilde{h}_{f,\delta},g_\delta]_0
=\sum\limits_{\delta\in\{0,1\}^d}\sum\limits_{\alpha\in\mathbb N^d}h_{f,\delta,\alpha}\overline{g_{\delta,\alpha}}\rho_\alpha^{-2}
=[f,W_-G]_0.$
We then define the operator
$$S:H_+\rightarrow\mathcal E_+,\quad Sf=\tilde{H}_f.$$
It is readily verified that this operator is linear, that $[Sf,G]_0=[f,W_-G]_0$, and that it is bounded:
$$\|Sf\|_{\mathcal E+}
=\sup\limits_{\|G\|\le1}|[Sf,G]_0|
=\sup\limits_{\|G\|\le1}|[f,W_-G]_0|
\le\|f\|_{H_+}\|W_-\|.$$
For every polynomial tuple $P\in\mathcal E_+$ and $L\in\mathcal E_-$, all functions $E_\delta(P_\delta\circ  B)$ and $E_\delta(L_\delta\circ B)$ are analytic in a neighborhood of the closed polydisk, so the functions $W_+P$ and $W_-L$ belong to the classical Hardy space $H^2(\mathbb D^d)$.
Therefore,
$$[SW_+P,L]_0=[W_+P,W_-L]_0
=\langle W_0P,W_0L\rangle_{H^2(\mathbb D^d)}
=\langle P,L\rangle_{\oplus H^2(\mathbb D^d)}
=[P,L]_0.$$
Consequently, $SW_+P=P$ holds for every polynomials $P\in\mathcal E_+$.

Combining the density of polynomials in the space with the boundedness of the operator $S$ and $W_+$, we obtain $SW_+=I$. Let $p$ be a multi-variable polynomial and set $Q:=W_0^*p$.
Write $Q=(Q_\delta)_\delta$, where $Q_\delta(z)=\sum\limits_{\alpha\in\mathbb N^d}q_{\delta,\alpha}z^\alpha$.
Then
\begin{small}
\begin{equation*}
q_{\delta,\alpha}
=\langle Q_\delta,z^\alpha\rangle_{H^2(\mathbb D^d)}
=\langle Q,e_\delta\otimes z^\alpha\rangle_{\oplus H^2(\mathbb D^d)}
=\langle W_0^*p,e_\delta\otimes z^\alpha\rangle_{\oplus H^2(\mathbb D^d)}
=\langle p,E_\delta B^\alpha\rangle_{H^2(\mathbb D^d)}.
\end{equation*}
\end{small}
By the specific definitions,
$$e_{j,\delta_j}(z_j)B_j(z_j)^{\alpha_j}
=\left(\frac{s_jz_j}{1-\overline a_jz_j}\right)^{\delta_j}\left(\frac{z_j(a_j-z_j)}{1-\overline a_jz_j}\right)^{\alpha_j}
=s_j^{\delta_j}z_j^{\delta_j+\alpha_j}\frac{(a_j-z_j)^{\alpha_j}}{(1-\overline a_jz_j)^{\delta_j+\alpha_j}},$$
where the first factor is understood as one when $\delta_j=0$.
The function $R_{\delta,\alpha}(z)=\prod\limits_{j=1}^{d}s_j^{\delta_j}\frac{(a_j-z_j)^{\alpha_j}}{(1-\overline a_jz_j)^{\delta_j+\alpha_j}}$
is analytic in the polydisc, and its Taylor expansion is $R_{\delta,\alpha}(z)=\sum\limits_{\gamma\in\mathbb N^d}r_\gamma z^\gamma$.
Thus the Taylor expansion of $E_\delta  B^\alpha$ is $E_\delta(z)B^\alpha(z)
=\sum\limits_{\gamma\in\mathbb N^d}r_\gamma z^{\gamma+\alpha+\delta}$.
Therefore, the degree of every nonzero monomial in the $j$-th variable is at least  $\alpha_j+\delta_j$.
If there exists some variable $j$ such that $\alpha_j+\delta_j>\deg_{z_j}p$, then,
by the orthogonality of distinct monomials in the classical Hardy space, we have 
$$\langle p,E_\delta B^\alpha\rangle_{H^2(\mathbb D^d)}=0,\quad\ \mbox{i.e.,}\quad q_{\delta,\alpha}=0.$$
Thus, nonzero coefficients can only occur in the finite set
$$\{\alpha\in\mathbb N^d:\alpha_j+\delta_j\le\deg_{z_j}p,\ 1\le j\le d\}.$$
Consequently, each $Q_\delta$ is a polynomial, and hence $Q_\delta\in H_+$.
For any polynomial $G\in\mathcal E_-$, we have
$$[Sp,G]_0=[p,W_-G]_0
=\langle p,W_0G\rangle_{H^2(\mathbb D^d)}
=\langle Q,G\rangle_{\oplus H^2(\mathbb D^d)}
=[Q,G]_0.$$
Hence, $Sp=Q$, and consequently $W_+Sp=W_+Q=W_0Q=W_0W_0^*p=p.$
Therefore, by the density of polynomials and the boundedness of the operators $W_+$ and $S$, we obtain $W_+S=I$.
In summary, we have proved that the operator $W_+$ is bounded and invertible, with its inverse being $S$.
\end{proof}

Now, we can give the complete proof of Theorem \ref{thm:suff-new}.

\textbf{Proof of Theorem \ref{thm:suff-new}:}
For any $a=(a_1,\cdots,a_d)\in\mathbb D^d$, let $\varphi_j(z):=\frac{a_j-z}{1-\overline a_jz}$.
A direct computation yields
$$(e_{j,1}\circ\varphi_j)(z)=s_j\frac{\varphi_j(z)}{1-\overline a_j\varphi_j(z)}=\frac{a_j-z}{s_j}.$$
Let
$$F_\delta(z):=(E_\delta\circ\varphi)(z)
=\prod\limits_{j=1}^{d}\left(\frac{a_j-z_j}{s_j}\right)^{\delta_j}.$$
These functions are all polynomials.
Define the operator
$$V:\mathcal E_+\rightarrow H_+,\quad V((f_\delta)_\delta)=\sum\limits_{\delta\in\{0,1\}^d}F_\delta(f_\delta\circ  B).$$
Since $\|M_{z_j}\|_{H_+}\le N+1$, we have
$$\sum\limits_{\delta\in\{0,1\}^d}\|M_{F_\delta}\|^2_{H_+}
\le\sum\limits_{\delta\in\{0,1\}^d}\prod\limits_{j=1}^{d}\|M_{\left(\frac{a_j-z}{s_j}\right)^{\delta_j}}\|^2_{H_+}
\le\prod\limits_{j=1}^{d}\Bigg[\left(\frac{|a_j|+N+1}{s_j}\right)^2+1\Bigg].$$
Thus,
\begin{align*}
\|V((f_\delta)_\delta)\|_+
&=\|\sum\limits_{\delta\in\{0,1\}^d}M_{F_\delta}C_ B(f_\delta)\|_+\\
&\le\|C_B\|_{H_+}\sum\limits_{\delta\in\{0,1\}^d}\|M_{F_\delta}(f_\delta)\|_{H_+}\\
&\le\|C_B\|_{H_+}\left(\sum\limits_{\delta\in\{0,1\}^d}\|M_{F_\delta}\|_{H_+}^2\right)^{\frac{1}{2}}
\left(\sum\limits_{\delta\in\{0,1\}^d}\|f_\delta\|_+^2\right)^{\frac{1}{2}}\\
&\le \|C_B\|_{H_+}\prod\limits_{j=1}^{d}\left(1+\frac{(|a_j|+N+1)^2}{s_j^2}\right)^{\frac{1}{2}}\|(f_\delta)_\delta\|_{\mathcal E_+}.
\end{align*}
Therefore, the operator $V$ is bounded.
On the other hand, for any $f\in H_+$, the invertibility of $W_+$ implies that there exists $F=(f_\delta)_\delta\in\mathcal E_+$ such that $f=W_+F$.
Combining this with $B\circ \varphi=B$, we find
$$C_\varphi f
=C_\varphi W_+F
=\sum\limits_{\delta\in\{0,1\}^d}(E_\delta\circ\varphi)(f_\delta\circ B\circ\varphi)
=\sum\limits_{\delta\in\{0,1\}^d}F_\delta(f_\delta\circ B)
=VF
=VW_+^{-1}f.$$
Hence, the operator $C_\varphi$ is bounded, and $C_\varphi=VW_+^{-1}$.
Since $\varphi\circ\varphi=id$, it follows that $C_\varphi^2=I$ and $C_\varphi^{-1}=C_\varphi$.
	
Every coordinatewise automorphism $\Psi\in\operatorname{Aut}(\mathbb D^d)$ can be expressed as
$$\Psi(z)=(e^{i\theta_1}\varphi_1(z_1),\cdots,e^{i\theta_d}\varphi_d(z_d)).$$
Note that for $\theta=(\theta_1,\cdots\theta_d)$, the coordinate rotation $R_\theta(z)=(e^{i\theta_1}z_1,\cdots,e^{i\theta_d}z_d)$ induces a unitary operator on $H_+$:
$$C_{R_{\theta}}:z^\alpha\mapsto e^{i(\theta_1\alpha_1+\cdots+\theta_d\alpha_d)}z^\alpha.$$
Thus,
$$\|C_\Psi\|_{H_+}=\|C_\varphi C_{R_\theta}\|_{H_+}<\infty.$$
Furthermore, 
any $\Phi\in\operatorname{Aut}(\mathbb D^d)$ can be uniquely represented as
$$\Phi=(e^{i\theta_1}\varphi_1,\cdots,e^{i\theta_d}\varphi_d)\circ\sigma,\quad \sigma\in S_d.$$
Let $p_\sigma(z):=(z_{\sigma(1)},\cdots,z_{\sigma(d)})$.
Then the specific action of $\Phi$ is
$$\Phi(z)=(e^{i\theta_1}\varphi_1(z_{\sigma(1)}),\cdots,e^{i\theta_d}\varphi_d(z_{\sigma(d)}))
=(\Psi\circ p_{\sigma})(z).$$
Since $C_{p_{\sigma}}z^\alpha=z^{\sigma\cdot\alpha}$, we have $\|C_{p_{\sigma}}\|_{H_+}
=\sup\limits_{\alpha\in\mathbb N^d}\frac{\rho_{\sigma\cdot\alpha}}{\rho_\alpha}$, which is bounded by condition \condCPB{}.
Consequently,
$$\|C_{\Phi}\|_{H_+}
=\|C_{\Psi\circ p_{\sigma}}\|_{H_+}
=\|C_{p_{\sigma}}C_{\Psi}\|_{H_+}
\le\|C_{p_{\sigma}}\|_{H_+}\|C_{\Psi}\|_{H_+}.$$
Thus, the operator $C_{\Phi}$ is bounded and invertible on $H_+$.

\section{Multi-parameter Slow Oscillation and the Low-Degree Obstruction}

In this section, we show that boundedness of the automorphism-introduced composition operators implies \condMSO{} under a uniform bound on the weight ratios from degree zero to degree one. A bidisc example shows that this additional bound cannot be omitted.
\subsection{A necessary condition}
Before the main results here are some preliminaries we have to know.

\begin{proposition}
\label{prop:sym-MSO-new}
For $\widehat\rho$ defined by \eqref{eq:symmetrization-new},
if $\rho$ satisfies \condMSO{} with constant $A$, then
$\widehat\rho$ satisfies \condMSO{} with the \emph{same} constant $A$.
This assertion does not require \condCPB{}.
\end{proposition}
\begin{proof}
Set $u_\alpha=\log\rho_\alpha$ and
$G_\alpha=d!^{-1}\sum_\sigma u_{\sigma\cdot\alpha}$.
If $\beta=\widehat\alpha[j:p]$ and
$\gamma=\widehat\alpha[j:q]$ satisfy \eqref{eq:MSO-scale-new},
then $\sigma\cdot\beta$ and $\sigma\cdot\gamma$ differ only in the
coordinate $\sigma(j)$, with the same values $p,q$. Hence
\[
 |G_\beta-G_\gamma|
 \le\frac1{d!}\sum_{\sigma\in S_d}
 |u_{\sigma\cdot\beta}-u_{\sigma\cdot\gamma}|
 \le\log A.
\]
Exponentiating proves the claim.
\end{proof}

\begin{lemma}\label{lem:uniform}
Let \(I = [\frac{1}{2},\frac{2}{3}]\). If for every \( \phi \in Aut(\mathbb{D}^d)\), the composition operator induced by \(\phi\) is bounded, there exists \(K < \infty\) such that for all \(j,\alpha\) and \(a\in I\),
\begin{equation}
\| C_{T_{a}}: H^{2} ({\beta}_{j, \alpha}) \to H^{2} ({\beta}_{j, \alpha}) \| \leq K. 
\end{equation}
For example, one can take
\[
K = \max_{1 \leq j \leq d} \| C_{\Psi_{j, \frac{1}{2}}} \|^{2}.
\]
\end{lemma}

\begin{proof}
    Fix \(j, \alpha\), we have
\begin{equation}
H^{2}_{\rho}(\mathbb{D}^{d}) = \bigoplus_{\widehat{\alpha} [j:0]} H_{j, \alpha}. 
\end{equation}
For \(a\in (0,1)\), let
\[
T_{a} (\zeta) = \frac{a + \zeta}{1 + a \zeta}, \qquad \Psi_{j, a} (z) = (z_{1}, \dots , z_{j - 1}, T_{a} (z_{j}), z_{j + 1}, \dots , z_{d}).
\]
\(H_{j,\alpha}\) is invariant under \(C_{\Psi_{j,a}}\), and
\[
C_{\Psi_{j, a}} U_{j, \alpha} = U_{j, \alpha} C_{T_{a}}.
\]
Therefore,
\begin{equation}
\| C_{T_{a}}: H^{2} ({\beta}_{j, \alpha}) \to H^{2} ({\beta}_{j, \alpha}) \| = \| C_{\Psi_{j, a}} |_{H_{j, \alpha}} \| \leq \| C_{\Psi_{j, a}} \|. \label{msolem 1} 
\end{equation}
where the \(C_{\psi_{j,a}}\) on the right-hand side is an operator on the entire space \(H^2 _{\rho}(\mathbb{D}^d)\); once \(j,a,\rho\) are fixed, it does not contain the slice parameter \(\alpha\). In particular,
\[
\sup_{\alpha} \| C_{T_{a}}: H^{2} ({\beta}_{j, \alpha}) \to H^{2} ({\beta}_{j, \alpha}) \| \leq \| C_{\Psi_{j, a}} \| <   \infty .
\]
Using \cite[Lemma~4.4]{LLQR2025}, and taking \(r = \frac{1}{2}\), then for \(a \in I \subset [0, 4/5]\), we get
\[
\|C_{T_{a}}: H^{2} ({\beta}_{j, \alpha}) \to H^{2} ({\beta}_{j, \alpha})\| \le \|C_{T_r}: H^{2} ({\beta}_{j, \alpha}) \to H^{2} ({\beta}_{j, \alpha})\|^2   
\]
Combining (\ref{msolem 1}) and letting 
\[
K = \max_{1 \leq j \leq d} \| C_{\psi_{j, \frac{1}{2}}} \|^{2}
\]
we get
\[
\| C_{T_{a}}: H^{2} ({\beta}_{j, \alpha}) \to H^{2} ({\beta}_{j, \alpha}) \| \leq K.
\]
\end{proof}

\begin{lemma}\cite[Proposition~4.12]{LLQR2025} \label{lem:mobius}
There exist \(\delta > 0\) and \(N \in \mathbb{N}\) such that for \(n \ge N\) and \(\frac{4}{5}n \le m \le \frac{5}{4}n\),
\begin{equation}
\int_{1/2}^{2/3} |c_{m,n}(a)|^2 da \ge \frac{\delta}{n}. \label{lemllqr}
\end{equation}
where the \(c_{m,n}(a)\) is the m-th order Taylor coefficient of \(T_a(\zeta)^n\).
\end{lemma}

\textbf{Proof of Theorem~\ref{thm:mso}}.
For \(n \ge 0\), let
\begin{equation}
T_a(\zeta)^n = \sum_{m \ge 0} c_{m,n}(a) \zeta^m, \forall\zeta \in \mathbb{D}. 
\end{equation}
The orthonormal basis of the slice space is
\[
e_n^{j,\alpha}(\zeta) = \frac{\zeta^n}{{{\beta}_{j,\alpha}(n)}}.
\]
Thus,
\[
C_{T_a} e_n^{j,\alpha} = \sum_{m \ge 0} c_{m,n}(a) {\frac{{\beta}_{j,\alpha}(m)}{{\beta}_{j,\alpha}(n)}} e_m^{j,\alpha}.
\]
Let
\begin{equation}
B(a) = \left( c_{m,n}(a) {\frac{{\beta}_{j,\alpha}(m)}{{\beta}_{j,\alpha}(n)}} \right)_{m,n \ge 0} . \label{msoeq 7}
\end{equation}
By Lemma \ref{lem:uniform}, there exists K so that \(\|B(a)\|
 \le K\) for \(a \in I\), and \(K\) is independent of \(j, \alpha\). Computing the \(\ell^2\) norm of the \(n\)-th column of the matrix for \(n \ge 0\), we obtain
\begin{equation}
\sum_{m \ge 0} |c_{m,n}(a)|^2 {\beta}^2_{j,\alpha}(m) \le K^2 {\beta}^2_{j,\alpha}(n). \label{msoeq 1}
\end{equation}
Since \(\|B(a)^*\| \le K\), computing the \(\ell^2\) norm of the \(m\)-th row for \(m \ge 0\), we obtain
\begin{equation}
\sum_{n \ge 0} \frac{|c_{m,n}(a)|^2}{{\beta}^2_{j,\alpha}(n)} \le \frac{K^2}{{\beta}^2_{j,\alpha}(m)}. \label{msoeq 2}
\end{equation}

Let
\begin{equation}
E_n = \left[ \frac{4}{5}n, \frac{5}{4}n \right] \cap \mathbb{N}. 
\end{equation}
For \(n \ge N\), restricting (\ref{msoeq 1}) to \(m \in E_n\) and integrating over \(a \in I\), using \(|I| = 1/6\) and (\ref{lemllqr}), we obtain
\[
\frac{\delta}{n} \sum_{m \in E_n} {\beta}^2_{j,\alpha}(m) \le \frac{K^2}{6} {\beta}^2_{j,\alpha}(n).
\]
Therefore,
\begin{equation}
\sum_{m \in E_n} {\beta}^2_{j,\alpha}(m) \leq D_1 n {\beta}^2_{j,\alpha}(n), \quad D_1 = \frac{K^2}{6\delta}, \quad n \geq N. \label{msoeq 12}
\end{equation}
On the other hand, take \(m \ge \lceil 5N/4 \rceil\). If \(n \in E_m\), then \(n \ge 4m/5 \ge N\) and \(4/5 \le m/n \le 5/4\), hence
\[
\int_I |c_{m,n}(a)|^2 da \ge \frac{\delta}{n} \ge \frac{4\delta}{5m}.
\]
Restricting (\ref{msoeq 2}) to \(n \in E_m\) and integrating, we obtain
\[
\frac{4\delta}{5m} \sum_{n \in E_m} \frac{1}{{\beta}^2_{j,\alpha}(n)} \le \frac{K^2}{6{\beta}^2_{j,\alpha}(m)}.
\]
Thus,
\begin{equation}
\sum_{n \in E_m} \frac{1}{{\beta}^2_{j,\alpha}(n)} \le D_2 \frac{m}{{\beta}^2_{j,\alpha}(m)}, \quad D_2 = \frac{5K^2}{24\delta}, \quad m \ge \lceil \frac{5}{4}N \rceil. \label{msoeq 3}
\end{equation}
In particular, \(D_1, D_2\) are independent of \(j, \alpha\).

Let
\[
N_1 = \max \left\{ N, \lceil \frac{5}{4} N \rceil, 10 \right\}, \quad F_m^- := \left[ \frac{4}{5} m, m \right] \cap \mathbb{N}, \quad F_m^+ := \left[ m, \frac{5}{4} m \right] \cap \mathbb{N}.
\]
For \(m \ge N_1\), we have \(F_m^\pm \subseteq E_m\) and \(|F_m^\pm| \ge m/5\). For \(F = F_m^-\) or \(F_m^+\), the Cauchy-Schwarz inequality gives
\[
|F|^2 = \left( \sum_{k \in F} {{\beta}_{j,\alpha}(k)} \frac{1}{{{\beta}_{j,\alpha}(k)}} \right)^2 \le \left( \sum_{k \in F} {\beta}^2_{j,\alpha}(k) \right) \left( \sum_{k \in F} \frac{1}{{\beta}^2_{j,\alpha}(k)} \right).
\]
By (\ref{msoeq 3}),
\[
|F|^2 \le \left( \sum_{k \in F} {\beta}^2_{j,\alpha} (k) \right) D_2 \frac{m}{{\beta}^2_{j,\alpha} (m)},
\]
thus
\[
{\beta}^2_{j,\alpha}(m) \le \frac{25D_2}{m} \sum_{k \in F} {\beta}^2_{j,\alpha}(k), \quad F \in \{F_m^-, F_m^+\}.
\]
Now take \(m, n \ge N_1\), and assume \(\frac{4}{5}n \le m \le \frac{5}{4}n\).

Case 1: \(n \le m \le \frac{5}{4}n\). In this case, \(F_m^- \subseteq E_n\). By the above inequality and (\ref{msoeq 12}),
\[
{\beta}^2_{j,\alpha} (m) 
\le \frac{25D_2}{m} \sum_{k \in F_m^-} {\beta}^2_{j,\alpha} (k) 
\le \frac{25D_2}{m} \sum_{k \in E_n} {\beta}^2_{j,\alpha} (k) 
\le 25D_1 D_2 {\beta}^2_{j,\alpha} (n).
\]
Case 2: \(\frac{4}{5}n \le m \le n\). In this case, \(F_m^+ \subseteq E_n\), so
\[
{\beta}^2_{j,\alpha} \left(m\right) \le \frac{25D_2}{m} \sum_{k \in F_m^+} {\beta}^2_{j,\alpha} \left(k\right) \le 25D_1 D_2 \frac{n}{m} {\beta}^2_{j,\alpha} \left(n\right) \le \frac{125}{4} D_1 D_2 {\beta}^2_{j,\alpha} \left(n\right).
\]
Therefore, if we set
\begin{equation}
H :=\sqrt{ \max \left\{ 1, \frac{125}{4} D_1 D_2 \right\}}, 
\end{equation}
then \({\beta}_{j,\alpha}(m)/{\beta}_{j,\alpha}(n) \le H\). Since the interval \([4/5, 5/4]\) is symmetric with respect to taking reciprocals, swapping \(m\) and \(n\) also yields the same result. Hence,
\begin{equation}
H^{-1} \le \frac{{\beta}_{j,\alpha}(m)}{{\beta}_{j,\alpha}(n)} \le H, \quad m, n \ge N_1, \quad \frac{4}{5} \le \frac{m}{n} \le \frac{5}{4}. \label{msoeq 4}
\end{equation}

Take \(p, q \ge N_1\) satisfying (\ref{msoscale}), assume without loss of generality that \(p \ge q\). Then \(p - q \le q + 1\). Define
\begin{equation}
k_i = q + \left\lfloor \frac{i(p-q)}{10} \right\rfloor, \quad i = 0, 1, \dots, 10. 
\end{equation}
We have \(k_0 = q\), \(k_{10} = p\), and
\[
0 \le k_{i+1} - k_i \le \frac{p-q}{10} + 1 \le \frac{q+1}{10} + 1 \le \frac{q}{4} \le \frac{k_i}{4}
\]
(the second-to-last inequality uses \(q \ge 10\)). Consequently,
\[
1 \le \frac{k_{i+1}}{k_i} \le \frac{5}{4}.
\]
Applying (\ref{msoeq 4}) piecewise and multiplying the weight ratios over at most ten segments, we obtain
\begin{equation}
H^{-10} \le \frac{{\beta}_{j,\alpha}(p)}{{\beta}_{j,\alpha}(q)} \le H^{10}, \quad p, q \ge N_1, \quad \frac{1}{2} \le \frac{p+1}{q+1} \le 2. \label{msoeq 6}
\end{equation}
If \(p < q\), simply swap \(p\) and \(q\).

For fixed \(m, n \ge 1\), the \(z^m\) coefficient of
\[
T_a(z)^n = (a+z)^n(1+az)^{-n}
\]
is
\begin{equation}
c_{m,n}(a) = \sum_{r=0}^{\min\{m,n\}} (-1)^{m-r} \binom{n}{r} \binom{n+m-r-1}{m-r} a^{n+m-2r}. 
\end{equation}
The coefficient of the highest degree \(a^{n+m}\), which is \((-1)^m \binom{n+m-1}{m}\), is non-zero, so \(c_{m,n}(a)\) is a non-zero polynomial. Therefore,
\begin{equation}
J_{m,n} := \int_{1/2}^{2/3} |c_{m,n}(a)|^2 da > 0, \quad m, n \ge 1. 
\end{equation}
From the \(m\)-th term of the column estimate (\ref{msoeq 1}), integrating yields \(J_{m,n}{\beta}^2_{j,\alpha}(m) \le K^2 {\beta}^2_{j,\alpha}(n)/6\), which implies
\begin{equation}
\frac{{\beta}^2_{j,\alpha}(m)}{{\beta}^2_{j,\alpha}(n)} \le \frac{K^2}{6J_{m,n}}. \label{msoeq 5}
\end{equation}
If \(p, q \ge 1\) satisfy (\ref{msoscale}) and \(\min\{p, q\} < N_1\), then \(\max\{p, q\} \le 2N_1 - 1\). Take
\[
M := 2N_1 + 1, \quad J_* := \min_{1 \le m, n \le M} J_{m,n} > 0, \quad H_0 := \sqrt{\max \left\{ 1, \frac{K^2}{6J_*} \right\}}.
\]
Since the above involves only finitely many pairs of positive integers, \(J_* > 0\); here \(J_*\) is independent of \(j, \alpha\). From (\ref{msoeq 5}) and swapping \(m\) and \(n\), we obtain
\begin{equation}
H_0^{-1} \le \frac{{\beta}_{j,\alpha}(p)}{{\beta}_{j,\alpha}(q)} \le H_0, \quad p, q \ge 1, \quad \min\{p, q\} < N_1, \quad \frac{1}{2} \le \frac{p+1}{q+1} \le 2. 
\end{equation}

Combining (\ref{msoeq 5}) and (\ref{msoeq 6}), and using \({\beta}_{j,\alpha}(n) = \rho_{\widehat{\alpha}[j:n]}\), take
\begin{equation}
A_+ := \max\{H^{10}, H_0\}, 
\end{equation}
we obtain for all \(p, q \ge 1\) satisfying (\ref{msoscale}),
\begin{equation}
A_+^{-1} \le \frac{\rho_{\widehat{\alpha}[j:p]}}{\rho_{\widehat{\alpha}[j:q]}} \le A_+. \label{msoeq 10}
\end{equation}

Since \(T_{1/2}(0) = 1/2\), we know \(c_{0,1}(1/2) = 1/2\). The \((0,1)\) entry of matrix (\ref{msoeq 7}) is
\[
B(1/2)_{0,1} = \frac{1}{2} {\frac{{\beta}_{j,\alpha}(0)}{{\beta}_{j,\alpha}(1)}} = \frac{1}{2} \frac{\rho_{\widehat{\alpha}[j:0]}}{\rho_{\widehat{\alpha}[j:1]}}.
\]
From \(\|B(1/2)\| \le K\), we get
\begin{equation}
\frac{\rho_{\widehat{\alpha}[j:0]}}{\rho_{\widehat{\alpha}[j:1]}} \le 2K, \quad \forall j, \alpha. \label{msoeq 8}
\end{equation}
 On the other hand, the additional assumption (ii) gives
\begin{equation}
\frac{{\rho}_{\widehat{\alpha}[j:1]}}{{\rho}_{\widehat{\alpha}[j:0]}} \le L, \quad \forall j, \alpha. \label{msoeq 9}
\end{equation}
Taking the reciprocal of (\ref{msoeq 8}) and combining it with (\ref{msoeq 9}), we get
\begin{equation}
\frac{1}{2K} \le \frac{\rho_{\widehat{\alpha}[j:1]}}{\rho_{\widehat{\alpha}[j:0]}} \le L. \label{msoeq 11}
\end{equation}
Now take
\begin{equation}
A := \max\{1, A_+, L, 2K\}. 
\end{equation}
For any \(p, q \in \mathbb{N}\) satisfying (\ref{msoscale}):
\begin{enumerate}
    \item[(1)] If \(p, q \ge 1\), then (\ref{msobound}) follows from (\ref{msoeq 10});
    \item[(2)] If \(p = q = 0\), the weight ratio is 1;
    \item[(3)] If exactly one index equals 0, then (\ref{msoscale}) forces the other index to be 1, so (\ref{msobound}) follows from (\ref{msoeq 11}).
\end{enumerate}
Thus, all coordinates, slices, and indices satisfy the uniform estimate (\ref{msobound}). This proves Theorem \ref{thm:mso}.

\begin{remark}
    In the above proof, the \((0,1)\) matrix entry of the composition operator gives a uniform upper bound for \(\frac{{\rho}_{\widehat{\alpha}[j:0]}}{{\rho}_{\widehat{\alpha}[j:1]}}\); however, since \(T_a(z)^0 = 1\), the \((1,0)\) matrix entry is zero, and the same argument cannot control \(\frac{{\rho}_{\widehat{\alpha}[j:0]}}{{\rho}_{\widehat{\alpha}[j:1]}}\). Therefore, among the infinitely many slices of the polydisc, the additional uniform upper bound for the zero-order positive direction is not redundant.
\end{remark} 
Theorem~\ref{thm:necessity-new} follows from Theorem~\ref{thm:mso}. 
\subsection{A counterexample}
\begin{proposition}
Define the bidisc weight
\begin{equation}
\rho_{m,n} = \begin{cases}
1, & m = n = 0, \\
(n+1)^{-1/2}, & m = 0, n \ge 1, \\
(m+1)^{-1/2}, & n = 0, m \ge 1, \\
1, & m, n \ge 1.
\end{cases} \label{ex 1}
\end{equation}
Then:
\begin{enumerate}
    \item[(i)] \(H^{2}_{\rho}(\mathbb{D}^{2})\) is a Hilbert space of analytic functions that is polynomially dense and has continuous point evaluation functionals;
    \item[(ii)] For any \(\Phi \in \mathrm{Aut}(\mathbb{D}^2)\), the composition operator \(C_{\Phi}f = f \circ \Phi\) is bounded and boundedly invertible on this space;
    \item[(iii)] \(\rho_{m,n} = \rho_{n,m}\), so the coordinate exchange action is unitary, and the coordinate permutation condition \condCPB{} holds with constant 1;
    \item[(iv)] \(\rho\) satisfies the positive-order slow oscillation $\condMSOr{}$ with \(R=2\) and a uniform upper bound for the zero-order inverse weight ratio, but does not satisfy \condMSO{};
    \item[(v)] Both coordinate multiplication operators \(M_{z_1}, M_{z_2}\) are unbounded.
\end{enumerate}

\end{proposition}

\begin{proof}
    
Direct verification from the four cases in (\ref{ex 1}) shows that for all \(m, n \in \mathbb{N}\),
\begin{equation}
\rho_{m, n}^{2} \geq \frac{1}{(m + 1) (n + 1)}. 
\end{equation}
Fix \(z = (z_{1},z_{2})\in \mathbb{D}^{2}\), for \(f = \sum_{m,n\leq 0}a_{m,n}z^m_1z^n_2 \in  H^2_{\rho}( \mathbb{D}^2)\), applying the Cauchy-Schwarz inequality, we obtain
\begin{align*}
\sum_{m, n \geq 0} | a_{m, n} z_{1}^{m} z_{2}^{n} | 
&\leq \Big (\sum_{m, n \geq 0} | a_{m, n} |^{2} \rho_{m, n}^{2} \Big)^{\frac{1}{2}} \Big (\sum_{m, n \geq 0} \frac{| z_{1} |^{2 m} | z_{2} |^{2 n}}{\rho_{m , n}^{2}} \Big)^{\frac{1}{2}} \\
&\leq \| f \|_{\rho} \Big (\sum_{m \geq 0} (m + 1) | z_{1} |^{2 m} \Big)^{\frac{1}{2}} \Big (\sum_{n \geq 0} (n + 1) | z_{2} |^{2 n} \Big)^{\frac{1}{2}} \\
&= \frac{\| f \|_{\rho}}{(1 - | z_{1} |^{2}) (1 - | z_{2} |^{2})},
\end{align*}
where \(\sum_{m\geq 0}(m + 1)t^m = (1 - t)^{-2}\) (for \(|t| < 1\)).

 Then the power series converges uniformly and absolutely on any compact subset, hence its sum is a holomorphic function; moreover,
\begin{equation}
| f (z_{1}, z_{2}) | \leq \frac{\| f \|_{\rho}}{(1 - | z_{1} |^{2}) (1 - | z_{2} |^{2})}. \label{ex 9}
\end{equation}
Therefore, the point evaluation functionals are continuous. The coefficient transformation \(f \mapsto (a_{m,n}\rho_{m,n})_{m,n}\) maps this space isometrically onto \(\ell^2 (\mathbb{N}^2)\), so the space is complete; the finite-support coefficient arrays are dense, hence the space is polynomially dense.

Fix the degree of the second coordinate \(k\in \mathbb{N}\), and denote
\begin{equation}
\mathcal{H}_{k} = \overline{{\operatorname{span}}} \{z_{1}^{m} z_{2}^{k}: m \geq 0 \}, \qquad H^{2}_{\rho} (  \mathbb{D}^{2}) = \bigoplus_{k \geq 0} \mathcal{H}_{k}. 
\end{equation}
Let \({\beta}_{m}^{(k)} = \rho_{m,k}\). Then
\begin{equation}
{\beta}_{m}^{(0)} = \frac{1}{m + 1} \quad (m \geq 0), \qquad {\beta}_{m}^{(k)} = \begin{cases}
(k + 1)^{- 1}, & m = 0, \\
1, & m \geq 1,
\end{cases} \quad (k \geq 1). \label{ex 2}
\end{equation}
Fix \(\varphi \in \mathrm{Aut}(\mathbb{D})\), and define
\[
\Psi_{\varphi} (z_{1}, z_{2}) = (\varphi (z_{1}), z_{2}).
\]
Then \(C_{\Psi_{\varphi}}\mathcal{H}_k\subseteq \mathcal{H}_k\), and its restriction to \(\mathcal{H}_k\) is unitarily equivalent to the one-variable \(C_\varphi\) with square monomial norm weights \(W^{(k)}=({\beta}^{(k)}_m)\), and for convenience we treat the two functions under the unitary map as the same one in following statement.

By (\ref{ex 2}), the 0-th slice is isometrically isomorphic to the normalized Bergman space \(A^2 (\mathbb{D})\):
\[
\left\| \sum_{m \geq 0} b_{m} z^{m} \right\|_{W^{(0)}}^{2} = \sum_{m \geq 0} \frac{| b_{m} |^{2}}{m + 1} = \int_{\mathbb{D}} | u (z) |^{2} d A (z),
\]
where \(dA(z) = \pi^{-1}dxdy\) and \(u(z)\in A^2 (\mathbb{D})\). Let \(b = \varphi (0)\), \(r = |b| < 1\). The derivatives of the disc automorphism and its inverse satisfy
\begin{equation}
\sup_{w \in \mathbb{D}} | (\varphi^{- 1})^{\prime} (w) | \leq \frac{1 + r}{1 - r}. 
\end{equation}
Indeed, if \(\psi = \varphi^{-1}\), then the parameter modulus in the standard fractional representation of \(\psi\) is \(r\), and we have
\[
| \psi^{\prime} (w) | = \frac{1 - r^{2}}{| 1 - \overline{{\xi}} w |^{2}} \leq \frac{1 - r^{2}}{(1 - r)^{2}} = \frac{1 + r}{1 - r}, \qquad | \xi | = r.
\]
The complex area change-of-variables formula gives
\begin{equation}
\| u \circ \varphi \|_{A^{2}}^{2} = \int_{\mathbb{D}} | u (w) |^{2} | \psi^{\prime} (w) |^{2} d A (w) \leq \left(\frac{1 + r}{1 - r}\right)^{2} \| u \|_{A^{2}}^{2}. \label{ex 7}
\end{equation}
Hence, the operator norm on the 0-th slice does not exceed \((1 + r) / (1 - r)\).

Let \(\varepsilon_{k} = (k + 1)^{-\frac{1}{2}}\in (0,1]\). For any \(g = c + h\), where \(h(0) = 0\), by (\ref{ex 2}) we have
\begin{equation}
\| g \|_{{\beta}^{(k)}}^{2} = \varepsilon_{k}^{2} | c |^{2} + \| h \|_{H^{2}}^{2}. \label{ex 3}
\end{equation}
In the meanwhile, we know
\[
g \circ \varphi = (c + h (b)) + (h \circ \varphi - h (b)),
\]
and the second term vanishes at the origin, so the two terms are orthogonally separated under the coefficient norm in (\ref{ex 3}):
\begin{equation}
\| g \circ \varphi \|_{{\beta}^{(k)}}^{2} = \varepsilon_{k}^{2} | c + h (b) |^{2} + \| h \circ \varphi - h (b) \|_{H^{2}}^{2}. \label{ex 6}
\end{equation}
Since \(h(z) = \sum_{m\geq 1}h_mz^m\), the Cauchy-Schwarz inequality gives
\begin{equation}
| h (b) | \leq \| h \|_{H^{2}} \left(\sum_{m \geq 1} r^{2 m}\right)^{\frac{1}{2}} = \underbrace{\frac{r}{\sqrt{1 - r^{2}}}}_{L_{r}} \| h \|_{H^{2}}. \label{ex 4}
\end{equation}
The composition operator estimate for automorphisms of the classical Hardy space on p.121 of \cite{CowenMacCluer1995} is
\begin{equation}
\| h \circ \varphi \|_{H^{2}} \leq \underbrace{\sqrt{\frac{1 + r}{1 - r}}}_{R_{r}} \| h \|_{H^{2}}. 
\end{equation}
Since the constant term is orthogonal to the remaining Taylor coefficients in \(H^2\),
\begin{equation}
\| h \circ \varphi - h (b) \|_{H^{2}}^{2} = \| h \circ \varphi \|_{H^{2}}^{2} - | h (b) |^{2} \leq R_{r}^{2} \| h \|_{H^{2}}^{2}. \label{ex 5}
\end{equation}
Using \(\varepsilon_{k} \leq 1\) and (\ref{ex 4}),
\[
\varepsilon_{k} | c + h (b) | \leq \varepsilon_{k} | c | + L_{r} \| h \|_{H^{2}}.
\]
Applying \((x + L_r y)^2 \leq (1 + L_r^2)(x^2 + y^2)\), from (\ref{ex 6})-(\ref{ex 5}) we obtain
\begin{align*}
\| g \circ \varphi \|_{\beta^{(k)}}^{2} 
&\leq (\varepsilon_{k} | c | + L_{r} \| h \|_{H^{2}})^{2} + R_{r}^{2} \| h \|_{H^{2}}^{2} \\
&\leq (1 + L_{r}^{2} + R_{r}^{2}) (\varepsilon_{k}^{2} | c |^{2} + \| h \|_{H^{2}}^{2}) \\
&= (1 + L_{r}^{2} + R_{r}^{2}) \| g \|_{{\beta}^{(k)}}^{2}.
\end{align*}
Thus,
\begin{equation}
\| C_{\varphi}: H^{2} ({\beta}^{(k)}) \to H^{2} ({\beta}^{(k)}) \| \leq D_{\varphi} := \sqrt{1 + \frac{r^{2}}{1 - r^{2}} + \frac{1 + r}{1 - r}}, \quad k \geq 1. \label{ex 8}
\end{equation}
Here \(D_{\varphi}\) depends only on the fixed disc automorphism \(\varphi\) and is completely independent of the slice index \(k\).

According to (\ref{ex 7}) and (\ref{ex 8}), let
\begin{equation}
K_{\varphi} = \max \left\{\frac{1 + r}{1 - r}, D_{\varphi} \right\} <   \infty .
\end{equation}
For \(f = \sum_{k\geq 0}f_k\) (with \(f_{k}\in \mathcal{H}_{k}\) and only finitely \(f_k\) nonzero), using orthogonality we obtain
\[
\| C_{\Psi_{\varphi}} f \|_{\rho}^{2} = \sum_{k \geq 0} \| C_{\Psi_{\varphi}} f_{k} \|_{\rho}^{2} \leq K_{\varphi}^{2} \sum_{k \geq 0} \| f_{k} \|_{\rho}^{2} = K_{\varphi}^{2} \| f \|_{\rho}^{2}.
\]
The estimate can be extended to the entire space by density of the finite direct sums and due to the point evaluation continuity in (\ref{ex 9}), the extension is indeed the function composition \(f \mapsto f \circ \Psi_{\varphi}\). Hence,
\begin{equation}
\| C_{\Psi_{\varphi}} \|_{\rho} \leq K_{\varphi} <   \infty . 
\end{equation}

By (\ref{ex 1}), \(\rho_{m,n} = \rho_{n,m}\). Hence, exchanging coordinates,
\[
P (z_{1}, z_{2}) = (z_{2}, z_{1})
\]
induces a unitary operator, because
\[
\| C_{P} f \|_{\rho}^{2} = \sum_{m, n \geq 0} | a_{m, n} |^{2} \rho_{n, m}^{2} = \sum_{m, n \geq 0} | a_{m, n} |^{2} \rho_{m, n}^{2} = \| f \|_{\rho}^{2}.
\]
Therefore, any disc automorphism acting on the second coordinate also induces a bounded composition operator (by conjugating with \(C_P\) and the first-coordinate operator). Every analytic automorphism of the bidisc has the standard form
\[
\Phi (z_{1}, z_{2}) = \big (\varphi_{1} (z_{\sigma (1)}), \varphi_{2} (z_{\sigma (2)}) \big), \quad \varphi_{1}, \varphi_{2} \in \operatorname{Aut} (\mathbb{D}), \sigma \in S_{2}.
\]
Thus, \(C_{\Phi}\) is the product of finitely many single-coordinate automorphism composition operators and the coordinate exchange operator, hence bounded. Also, \(\Phi^{-1}\) still belongs to \(\mathrm{Aut}(\mathbb{D}^2)\), so \(C_{\Phi^{-1}}\) is also bounded. From the composition identities
\[
C_{\Phi^{- 1}} C_{\Phi} = C_{\Phi} C_{\Phi^{- 1}} = I,
\]
we obtain
\begin{equation}
C_{\Phi} \in \mathcal{B} (H^{2} (\rho ; \mathbb{D}^{2})), \quad C_{\Phi}^{- 1} = C_{\Phi^{-1}}, \quad \forall \Phi \in \operatorname{Aut} (\mathbb{D}^{2}). \label{ex 12}
\end{equation}

For the first coordinate direction, fix the second index \(k\): if \(k\geq 1\), then \(\rho_{m,k} = 1\) for every \(m\geq 1\), so the positive-order weight ratio is identically 1; if \(k = 0\), then \(\rho_{m,0} = (m + 1)^{-\frac{1}{2}}\), hence
\[
\frac{\rho_{p , 0}}{\rho_{q , 0}} = \sqrt{\frac{q + 1}{p + 1}}.
\]
As long as \(p, q \geq 1\) and \(\frac{1}{2} \leq (p + 1) / (q + 1) \leq 2\), we have
\[
2^{- \frac{1}{2}} \leq \frac{\rho_{p , k}}{\rho_{q , k}} \leq 2^{\frac{1}{2}}, \quad k \geq 0.
\]
The second coordinate direction yields the same conclusion by symmetry. 
Meanwhile, \(\rho_{m,n} = \rho_{n,m}\) shows that \condCPB{} holds with constant 1.

For \(k \geq 1\), by (\ref{ex 1}),
\begin{equation}
\frac{\rho_{1 , k}}{\rho_{0 , k}} = \sqrt{k + 1} \xrightarrow [ k \to \infty ]{} \infty , \quad \frac{\rho_{0 , k}}{\rho_{1 , k}} = \frac{1}{\sqrt{k + 1}} \leq 1. \label{ex 10}
\end{equation}
When \(k = 0\), \(\rho_{1,0} / \rho_{0,0} = 2^{-\frac{1}{2}}\) and \(\rho_{0,0} / \rho_{1,0} = \sqrt{2}\). Thus, in the two symmetric coordinate directions,
\begin{equation}
\sup_{j, \widehat{\alpha}} \frac{\rho_{\widehat{\alpha} [ j : 0 ]}}{\rho_{\widehat{\alpha} [ j : 1 ]}} = \sqrt{2} <   \infty , \quad \sup_{j, \widehat{\alpha}} \frac{\rho_{\widehat{\alpha} [ j : 1 ]}}{\rho_{\widehat{\alpha} [ j : 0 ]}} = \infty .
\end{equation}
 In the definition of \condMSO{}, take the first coordinate, another coordinate index \(k\geq 1\), and let \(p = 1,q = 0\); then
\[
\frac{p + 1}{q + 1} = 2
\]

satisfies scaling condition exactly, but (\ref{ex 10}) shows that the required weight ratio cannot be uniformly controlled by a constant independent of \(k\). Therefore,
\begin{equation}
\rho \notin \text{\condMSO}. \label{ex 11}
\end{equation}
Thus, (\ref{ex 12}) and (\ref{ex 11}) together yield the non-implication required for the counterexample.

Take \(k\geq 1\) and let
\[
e_{0, k} = \frac{z_{2}^{k}}{\rho_{0 , k}}, \quad \| e_{0, k} \|_{\rho} = 1.
\]
Then
\[
\| M_{z_{1}} e_{0, k} \|_{\rho} = \frac{\rho_{1 , k}}{\rho_{0 , k}} = \sqrt{k + 1} \longrightarrow \infty .
\]
Hence \(M_{z_1}\) is unbounded. By coordinate symmetry, \(M_{z_2}\) is also unbounded.
\end{proof}

\begin{remark}
    
 This example shows that, in the category of general polydisc positive monomial weight spaces, without imposing a uniform upper bound condition on the zero-order forward weight ratio, one cannot deduce \condMSO{} involving zero-order comparison solely from the boundedness of all automorphism composition operators. If one additionally assumes
\[
\sup_{j, \widehat{\alpha}} \frac{\rho_{\widehat{\alpha} [ j : 1 ]}}{\rho_{\widehat{\alpha} [ j : 0 ]}} <   \infty ,
\]
then, combined with the previously proven result ``boundedness of automorphisms implies positive-order slow oscillation and zero-order inverse boundedness'', \condMSO{} can be completed. This counterexample proves that the above additional condition cannot be directly removed from the boundedness of automorphisms.

\end{remark}

\section{Weight Regularization and Permutation-Invariant Representatives}
    
    In this section, we show that every weight satisfying \condMSO{} is uniformly comparable to a weight satisfying \condMPG{}. The construction uses multilinear interpolation on a dyadic logarithmic grid.

    \begin{proposition}\label{prop:mso-admissibility}
    Let $\rho=(\rho_\alpha)_{\alpha\in\mathbb N^d}$ be a positive
    weight satisfying \condMSO{} with constant $A\geq 1$.
    Set $s=\log_2 A$ and $\mathbf 0=(0,\ldots,0)\in {\mathbb{N}}^d$. Then
    \[
      A^{-d}\prod_{j=1}^d(\alpha_j+1)^{-s}
      \leq \frac{\rho_\alpha}{\rho_{\mathbf 0}}
      \leq A^d\prod_{j=1}^d(\alpha_j+1)^s
      \qquad (\alpha\in\mathbb N^d).
    \]
    In particular, $\rho_\alpha^{1/|\alpha|}\to 1$ as $|\alpha|\to\infty$,
    and $\rho$ is admissible. Consequently, every point evaluation on
    $H_\rho^2(\mathbb D^d)$ is bounded.
    \end{proposition}
    
    \begin{proof}
    Fix a direction $j$, keep the other coordinates fixed, and let
    $N=\alpha_j$ and $n_{\ell+1}=\lfloor n_\ell/2\rfloor$.
    Since
    \[
      1\leq\frac{n_\ell+1}{n_{\ell+1}+1}\leq 2,
    \]
    each step changes the corresponding weight by a factor in
    $[A^{-1},A]$. Put $k_j=\lceil\log_2(\alpha_j+1)\rceil$.
    The identity $n_\ell=\lfloor\alpha_j/2^\ell\rfloor$ gives $n_{k_j}=0$.
    Thus replacing the $j$th coordinate by zero changes the weight
    by a factor in $[A^{-k_j},A^{k_j}]$. Applying this argument in
    succession to each coordinate, with the same constant $A$, yields
    \[
      A^{-\sum_{j=1}^d k_j}
      \leq \frac{\rho_\alpha}{\rho_{\mathbf 0}}
      \leq A^{\sum_{j=1}^d k_j}.
    \]
    The two-sided bounds follow from
    $k_j\leq 1+\log_2(\alpha_j+1)$. Since each $\alpha_j+1\leq 1+|\alpha|$,
    we also have
    \[
      |\log\rho_\alpha|
      \leq |\log\rho_{\mathbf 0}|+d\log A+ds\log(1+|\alpha|).
    \]
    Dividing by $|\alpha|$ and exponentiating gives the asserted root limit.
    
    For $w\in\mathbb D^d$, the lower bound on $\rho_\alpha$ gives
    \[
      \sum_{\alpha\in\mathbb N^d}\frac{|w^\alpha|^2}{\rho_\alpha^2}
      \leq \frac{A^{2d}}{\rho_{\mathbf 0}^2}
         \prod_{j=1}^d\left(\sum_{n=0}^\infty(n+1)^{2s}|w_j|^{2n}\right)
      <\infty.
    \]
    Each one-variable series converges by the ratio test when $w_j\ne 0$,
    and is equal to $1$ when $w_j=0$. This is precisely admissibility.
    Boundedness of point evaluation follows by Cauchy--Schwarz in the
    coefficient norm.
    \end{proof}
    
    \begin{remark}
    The converse of Proposition~\ref{prop:mso-admissibility} fails.
    Indeed, take $\rho_\alpha=4^{|\alpha|}$. For every $w\in\mathbb D^d$,
    \[
      \sum_{\alpha\in\mathbb N^d}\frac{|w^\alpha|^2}{\rho_\alpha^2}
      =\prod_{j=1}^d\left(1-\frac{|w_j|^2}{16}\right)^{-1}<\infty,
    \]
    so $\rho$ is admissible and all point evaluations are bounded.
    However, for each $n\geq 1$ the indices $2n e_1$ and $n e_1$
    satisfy $(2n+1)/(n+1)<2$, while
    $\rho_{2n e_1}/\rho_{n e_1}=4^n\to\infty$. Thus no uniform
    constant in \condMSO{} exists.
\end{remark}
    
     \begin{proposition}
    \label{prop:comp-MSO-new}
    If $\rho\asymp\eta$, then $\rho$ satisfies \condMSO{} if and only
    if $\eta$ satisfies \condMSO{}. More precisely, if
    \eqref{eq:comparability-new} holds and $\rho$ satisfies \condMSO{}
    with constant $A$, then $\eta$ satisfies \condMSO{} with constant
    $A C/c$.
    \end{proposition}
    \begin{proof}
    For all indices appearing in \eqref{eq:MSO-condition-new}, factor
    \[
     \frac{\eta_{\widehat\alpha[j:p]}}
     {\eta_{\widehat\alpha[j:q]}}
     =\frac{\eta_{\widehat\alpha[j:p]}}
     {\rho_{\widehat\alpha[j:p]}}
     \frac{\rho_{\widehat\alpha[j:p]}}
     {\rho_{\widehat\alpha[j:q]}}
     \frac{\rho_{\widehat\alpha[j:q]}}
     {\eta_{\widehat\alpha[j:q]}}.
    \]
    The first and third factors are bounded between $c,C$ and $1/C,1/c$,
    respectively. The converse follows by exchanging the two weights.
    \end{proof}
        
    \begin{remark}
    \label{rem:MPG-noninvariant-new}
    Although \condMSO{} is preserved by uniformly comparable changes of
    weight, \condMPG{} need not be. For example,
    $\rho_\alpha\equiv1$ satisfies \condMPG{} and
    $\eta_\alpha=\exp((-1)^{|\alpha|})$ is uniformly comparable to $\rho$,
    but
    $|\log(\eta_{\alpha+e_j}/\eta_\alpha)|=2$ for all $\alpha,j$,
    so $\eta$ fails \condMPG{}. This explains why the regularization
    result is an existence statement about a representative of the
    comparability class.
    \end{remark}
    
    \textbf{Proof of theorem~\ref{thm:regularization-new}}
        For the forward, we construct an \condMPG{}weight from an \condMSO{} weight.
        
        Suppose \(\rho\) satisfies \condMSO{} with constant \(A \ge 1\). Let \(u_\alpha = \log \rho_\alpha\) and \(L = \log A \ge 0\). By the definition of \condMSO{}, whenever \(\frac{1}{2} \le \frac{p+1}{q+1} \le 2\), we have \(|u_{\widehat{\alpha}[j:p]} - u_{\widehat{\alpha}[j:q]}| \le L\).
        For \(k = (k_1, \dots, k_d) \in \mathbb{N}^d\), define the dyadic grid:
        \begin{equation}
            q(k) = (2^{k_1}-1, \dots, 2^{k_d}-1), \quad V(k) := u_{q(k)}.
        \end{equation}
        For a multi-index \(\alpha\), define the logarithmic coordinate map:
        \begin{equation}
            t(\alpha) = (\log_2(\alpha_1+1), \dots, \log_2(\alpha_d+1)).
        \end{equation}
        Note that \(q(k+e_j)_j + 1 = 2^{k_j+1} = 2(2^{k_j}) = 2(q(k)_j + 1)\). Thus, when comparing the \(j\)-th coordinate of \(q(k+e_j)\) and \(q(k)\), the ratio is exactly 2, which satisfies the scaling condition of \condMSO{}. Therefore,
        \begin{equation}
            |V(k+e_j) - V(k)| = |u_{q(k+e_j)} - u_{q(k)}| \le L.
        \end{equation}
            
        On each unit cube \(k + [0,1]^d\), construct the multi-linear interpolation function using the vertex values \(V(k+\epsilon)\), where \(\epsilon \in \{0,1\}^{d}\). If \(x = k + \theta\) with \(\theta \in [0,1]^d\),letting \(0^0=1\), define:
        \begin{equation}
            F(x) := \sum_{\epsilon \in \{0,1\}^d} V(k+\epsilon) \prod_{r=1}^d \theta_r^{\epsilon_r} (1-\theta_r)^{1-\epsilon_r}.
            \label{msompgeq 1}
        \end{equation}

        We now verify that the interpolation formula (\ref{msompgeq 1}) defines a continuous function on the entire domain \([0,\infty)^d\).
        
        First, for every \(\theta\in[0,1]^d\) and \(\varepsilon\in\{0,1\}^d\), the interpolation coefficients
        
            \[
            \lambda_\varepsilon(\theta)
            :=
            \prod_{r=1}^d
            \theta_r^{\varepsilon_r}(1-\theta_r)^{1-\varepsilon_r}
            \]
        
        are nonnegative. Moreover,
        
            \[
            \begin{aligned}
            \sum_{\varepsilon\in\{0,1\}^d}
            \lambda_\varepsilon(\theta)
            &=
            \prod_{r=1}^d
            \left[(1-\theta_r)+\theta_r\right]\\
            &=1.
            \end{aligned}
            \]
        
        Consequently, \(F(x)\) is a convex combination of the vertex values \(V(k+\varepsilon)\). In particular,
            
            \[
            \min_{\varepsilon\in\{0,1\}^d}V(k+\varepsilon)
            \leq F(x)\leq
            \max_{\varepsilon\in\{0,1\}^d}V(k+\varepsilon).
            \]
        
        Next, at a vertex \(x=k+\varepsilon^0\), where \(\varepsilon^0\in\{0,1\}^d\), the interpolation coefficient \(\lambda_\varepsilon(\varepsilon^0)\) equals \(1\) if \(\varepsilon=\varepsilon^0\), and \(0\) otherwise. Hence,
            
            \[
            F(k+\varepsilon^0)=V(k+\varepsilon^0).
            \]
            
        Thus, the interpolation reproduces the prescribed data at every lattice point.
        
        It remains to verify consistency on the common boundary faces of adjacent cubes. Consider two adjacent cubes    
            \[
            Q_k=k+[0,1]^d,\qquad
            Q_{k+e_j}=k+e_j+[0,1]^d,
            \]
        which share the face \(x_j=k_j+1\).
        
        For a point \(x=k+\theta\) on this face, we have \(\theta_j=1\). Therefore, all terms in (\ref{msompgeq 1}) with \(\varepsilon_j=0\) vanish, and the interpolation formula on \(Q_k\) reduces to
            \[
            F(x)=
            \sum_{\substack{\varepsilon\in\{0,1\}^d\\
            \varepsilon_j=1}}
            V(k+\varepsilon)
            \prod_{r\ne j}
            \theta_r^{\varepsilon_r}
            (1-\theta_r)^{1-\varepsilon_r}.
            \]
            
        On the other hand, in the coordinates of \(Q_{k+e_j}\), the same point has \(j\)-th coordinate zero. Hence only terms with \(\varepsilon'_j=0\) remain. By setting \(\varepsilon'=\varepsilon-e_j, \)  
        the corresponding vertices satisfy
            \[
            k+e_j+\varepsilon'=k+\varepsilon,
            \]
        and the interpolation coefficients in all remaining coordinates coincide. Therefore, the two interpolation formulas agree on their common face.
        
        The same argument applies to intersections of several boundary faces. Thus, the local definitions are consistent on all overlaps.
        
        Finally, on each cube \(Q_k\), the interpolation formula is a polynomial in the local coordinates \(\theta_1,\ldots,\theta_d\), and hence is continuous. Since the local formulas agree on all common faces, they define a unique continuous function \(F\) on \([0,\infty)^d\).
        
        Therefore, the multi-linear interpolation in (\ref{msompgeq 1}) is well-defined, continuous, and reproduces the prescribed lattice data.
        
        Taking the partial derivative with respect to the \(j\)-th variable inside the cube yields,
        \begin{equation}
            \partial_j F(x) = \sum_{\epsilon' \in \{0,1\}^{d-1}} \big[ V(k+\epsilon'+e_j) - V(k+\epsilon') \big] \prod_{r \neq j} \theta_r^{\epsilon'_r} (1-\theta_r)^{1-\epsilon'_r}.
        \end{equation}
        The right-hand side is again a convex combination, so \(|\partial_j F(x)| \le \max_{\epsilon'} |V(k+\epsilon'+e_j) - V(k+\epsilon')| \le L\).
        Since \(F\) is continuous on the boundaries and has bounded partial derivatives inside, the Mean Value Theorem and piecewise integration yield the global coordinate Lipschitz estimate
        \begin{equation}
            |F(x + t e_j) - F(x)| \le L|t|, \quad \forall x, x+te_j \in [0, \infty)^d.
        \end{equation}
                
        For \(\alpha \in \mathbb{N}^d\), define the regularized weight as
        \begin{equation}
            \widetilde{\rho}_\alpha := \exp(F(t(\alpha))).
        \end{equation}
        Let \(k_j = \lfloor \log_2(\alpha_j+1) \rfloor \), where \(1\le j \le d\), so that \(1 \le \frac{\alpha_j+1}{q(k)_j+1} < 2\).
        Starting from \(q(k)\), successively change the \(d\) coordinates to \(\alpha_j\). Each step changes only one coordinate and satisfies the scaling condition, so by \condMSO{}, we have
        \begin{equation}
            |u_\alpha - V(k)| \le dL.
        \end{equation}
        On the other hand, \(t(\alpha)\) lies in the cube \(k+[0,1]^d\), so \(F(t(\alpha))\) is a convex combination of the vertex values \(V(k+\epsilon)\). Moving from \(k\) along the coordinates of \(\epsilon\) to \(k+\epsilon\) takes at most \(dL\), hence
        \begin{equation}
            |F(t(\alpha)) - V(k)| \le dL.
        \end{equation}
        Combining the two inequalities
        \begin{equation}
            |\log \widetilde{\rho}_\alpha - \log \rho_\alpha| = |F(t(\alpha)) - u_\alpha| \le |F(t(\alpha)) - V(k)| + |V(k) - u_\alpha| \le 2dL.
        \end{equation}
        Exponentiating yields the explicit comparability estimate:
        \begin{equation}
            e^{-2dL} \le \frac{\widetilde{\rho}_\alpha}{\rho_\alpha} \le e^{2dL}, \quad \forall \alpha \in \mathbb{N}^d.
        \end{equation}
        
        By the Lipschitz property of \(F\),
        \begin{equation}
            \left| \log \frac{\widetilde{\rho}_{\alpha+e_j}}{\widetilde{\rho}_\alpha} \right| = |F(t(\alpha+e_j)) - F(t(\alpha))| \le L \left| \log_2 \frac{\alpha_j+2}{\alpha_j+1} \right|.
        \end{equation}
        Using \(\log_2(1+x) \le x / \log 2\), we obtain
        \begin{equation}
            (\alpha_j+1) \left| \log \frac{\widetilde{\rho}_{\alpha+e_j}}{\widetilde{\rho}_\alpha} \right| \le \frac{L}{\log 2}.
        \end{equation}
        Thus, \(\widetilde{\rho}\) satisfies \condMPG{}.
        
        Now, let us consider the opposite direction. Suppose the weight \(\rho\) satisfies \condMPG{}, meaning there exists \(M > 0\) such that for all \(\alpha, j\), we have \(\left| \log \frac{\rho_{\alpha+e_j}}{\rho_\alpha} \right| \le \frac{M}{\alpha_j+1}\).
        Fix the coordinate direction \(j\) and the other coordinates, and assume \(p \le q\) with the scaling condition \(\frac{1}{2} \le \frac{p+1}{q+1} \le 2\). Summing along the \(j\)-th coordinate from \(p\) to \(q\), then
        \begin{equation}
            \left| \log \frac{\rho_{\widehat{\alpha}[j:q]}}{\rho_{\widehat{\alpha}[j:p]}} \right| \le M \sum_{r=p}^{q-1} \frac{1}{r+1} \le M \left( 1 + \log \frac{q+1}{p+1} \right) \le M(1 + \log 2).
        \end{equation}
        Swapping \(p\) and \(q\) handles the other direction. Thus, \(\rho\) satisfies \condMSO{} with constant \(A_\rho = e^{M(1+\log 2)}\). Since \condMSO{} is preserved under uniformly comparable weights, if \(\rho \asymp \eta\) and \(\eta\) satisfies \condMPG{}, then \(\rho\) also satisfies MSO. This concludes the proof of Theorem \ref{thm:regularization-new}.

    \begin{remark}
    The \condMSO{} condition does not imply \condMPG{}. For
    $\alpha\in\mathbb N^d$, define
    \[
      \rho_\alpha=
      \begin{cases}
        1, & \alpha_1 \text{ even},\\
        2, & \alpha_1 \text{ odd}.
      \end{cases}
    \]
    Every ratio of two weights lies in $[1/2,2]$, so \condMSO{} holds with
    $A=2$. On the other hand, increasing $\alpha_1$ by one reverses
    its parity, so
    \[
      (\alpha_1+1)\left|\log
        \frac{\rho_{\alpha+e_1}}{\rho_\alpha}\right|
      =(\alpha_1+1)\log 2\longrightarrow\infty
      \qquad \text{as }\alpha_1\to\infty.
    \]
    Thus $\rho$ fails \condMPG{}, although it is uniformly comparable to
    the constant weight $\eta_\alpha=1$, which satisfies \condMPG{}.
    \end{remark}

    \begin{remark}
    \label{rem:independence-new}
     On the bidisc, the weight
    $\rho_{m,n}=(m+1)^s(n+1)^t$ with $s\ne t$ satisfies both
    \condMPG{} and \condMSO{}, but fails \condCPB{} because the
    coordinate-swap ratio is unbounded. Conversely,
    $\rho_{m,n}=e^{m+n}$ is strictly permutation-invariant (hence
    \condCPB{}, but fails \condMSO{} because \(\rho_{p,n}/\rho_{q,n}=e^{q+1}\to\infty\) if \(p=2q+1\).
    \end{remark}

\section{Applications}
In this section, we consider two applications of the main results.
An automorphism is invertible, and its composition operator can implement a simultaneous similarity on the original space.
A finite Blaschke product can be many-to-one.
The corresponding intertwiner maps several copies of the original space onto the target, with multiplicity determined by the coordinate degrees.
In each problem a single operator must intertwine every coordinate.

\subsection{Weak homogeneity}
B. Bagchi and G. Misra studied homogeneous operators through the M$\ddot{o}$bius group and its projective unitary representations \cite{BM}.
S. Ghara studied similarity orbits for the same group action \cite{Ghara2020}.
On the polydisc, P. Deb and S. Hazra constructed Cowen-Douglas tuples from matrix-valued kernels that are quasi-invariant under the coordinatewise M$\ddot{o}$bius group \cite{DebHazra2023}.
A natural generalization is to study the weakly homogeneous tuples.

\begin{definition}\cite{BM}\label{definition5.1}
A bounded commuting $d$-tuple $T=(T_1,\cdots,T_d)$ whose Taylor joint spectrum is contained in $\overline{\mathbb D^d}$ is said to be weakly homogeneous if for any automorphism  $\Phi=(\Phi_1,\cdots,\Phi_d)\in\operatorname{Aut}(\mathbb D^d)$, there exists a bounded invertible operator $X_\Phi$ such that 
$$X_\Phi T_j=\Phi_j(T)X_\Phi,\quad 1\le j\le d.$$
\end{definition}

We now turn to the coordinate multiplication tuple $M_z=(M_{z_1},\cdots,M_{z_d})$ on $H^2_\rho(\mathbb D^d)$.
Under condition \condMPG{}, each coordinate multiplication operator is bounded by Lemma \ref{lemma2.3}.
The connection between composition operators and weak homogeneity arises naturally from the action of automorphisms on the coordinate functions.
Indeed, let  $\Phi\in\operatorname{Aut}(\mathbb D^d)$. 
For every $f\in H^2_\rho(\mathbb D^d)$, we have the pointwise identity
\[
(z_jf)\circ\Phi=\Phi_j(f\circ\Phi),\ 1\le j\le d.
\]
Consequently, whenever $C_\Phi$ and $C_{\Phi^{-1}}$ are bounded on $ H^2_\rho(\mathbb D^d)$, the operator $C_\Phi$ is boundedly invertible, with inverse $C_{\Phi^{-1}}$, and satisfies $C_\Phi M_{z_j}=M_{\Phi_j}C_\Phi$ for $1\le j\le d$.

To relate this intertwining identity to Definition \ref{definition5.1}, we need to identify $M_{\Phi_j}$ with $\Phi_j(M_z)$ in the sense of the Taylor holomorphic functional calculus.
Since every automorphism of the polydisc extends holomorphically to a neighborhood of the closed polydisc, this identification follows from the rational functional calculus provided that $\sigma_{Taylor}(M_z)\subseteq\overline{\mathbb D^d}$.
Under this spectral assumption, we obtain $C_\Phi M_{z_j}C_{\Phi}^{-1}=\Phi_j(M_z)$ for $1\le j\le d$.

Thus, the weak homogeneity of the coordinate multiplication tuple follows from the spectral inclusion above and the boundedness of the composition operators induced by all automorphisms of the polydisc.
The latter has already been established in Theorem \ref{thm:suff-new} under \condMPG{} and \condCPB{}.
The following lemma shows that condition  \condMPG{} alone suffices to determine the Taylor joint spectrum of $M_z$.

\begin{lemma}\label{lemma5.2}
If $\rho$ satisfies \condMPG{}, then the Taylor joint spectrum of the coordinate multiplication tuple $M_z=(M_{z_1},\cdots,M_{z_d})$ on $H^2_\rho(\mathbb D^d)$ is $\overline{\mathbb D^d}$.
\end{lemma}
\begin{proof}
By Lemma \ref{lemma2.3}, we obtain $r(M_{z_j})=\lim\limits_{k\rightarrow\infty}\|M_{z_j}^k\|^{\frac{1}{k}}\le 1$,
which implies that $\sigma(M_{z_j})\subseteq\overline{\mathbb D}$.
If $\lambda\not\in\overline{\mathbb D^d}$, then $M_{z_j}-\lambda_jI$ is invertible for some $|\lambda_j|>1$.
Consequently, the Koszul complex is exact and so $\lambda\not\in\sigma_{Taylor}(M_z)$.
Thus, $\sigma_{Taylor}(M_z)\subseteq\overline{\mathbb D^d}$.
On the other hand, consider the row operator at the terminal end of the Koszul complex of $M_z-\lambda$ for arbitrary $\lambda\in\mathbb D^d$,
$$R_\lambda:H^2_\rho(\mathbb D^d)^{\oplus d}\rightarrow H^2_\rho(\mathbb D^d),\ R_\lambda(f_1,\cdots,f_d)=\sum\limits_{j=1}^{d}(M_{z_j}-\lambda_jI)f_j.$$
For arbitrary $f_1,\cdots,f_d\in H^2_\rho(\mathbb D^d)$, evaluation at $\lambda$ gives $R_\lambda(f_1,\cdots,f_d)(\lambda)=0$.
Thus, the range of $R_\lambda$ is contained in the kernel of the nonzero continuous evaluation, which is not the whole space $H^2_\rho(\mathbb D^d)$.
In particular, the constant function 1 does not belong to the range of $R_\lambda$, so $R_\lambda$ is not surjective.
Thus, the terminal part of the Koszul complex is not exact, which implies, by the definition of the Taylor joint spectrum, 
$\lambda\in\sigma_{Taylor}(M_z)$.
Since $\lambda\in\mathbb D^d$ was arbitrary, we conclude that $\mathbb D^d\subseteq\sigma_{Taylor}(M_z)$.
The Taylor joint spectrum is closed,  so the above inclusion further implies $\overline{\mathbb D^d}\subseteq\sigma_{Taylor}(M_z)$.
Together with the reverse inclusion, this yields the desired conclusion.
\end{proof}

\begin{theorem}
If $\rho$ satisfies \condMPG{} and \condCPB{}, the multiplication tuple $M_z$ on $H^2_\rho(\mathbb D^d)$ is weakly homogeneous.
\end{theorem}
\begin{proof}
By Lemma \ref{lemma5.2}, $\sigma_{Taylor}(M_z)=\overline{\mathbb D^d}$.
For every $\Phi\in\operatorname{Aut}(\mathbb D^d)$, Theorem \ref{thm:suff-new} ensures that 
$C_{\Phi}$ is boundedly invertible.
By the preceding discussion,
\[
C_\Phi M_{z_j}C_{\Phi}^{-1}=\Phi_j(M_z),\qquad 1\le j\le d.
\]
Therefore, taking $X_\Phi=C_\Phi$ in Definition \ref{definition5.1} completes the proof.
\end{proof}

\subsection{Douglas's Question and simultaneous similarity of finite Blaschke products}

Let $B$ be a finite Blaschke product of degree $m$.
On the classical Hardy space $H^2(\mathbb D)$, multiplication by $B$ is a pure isometry of multiplicity $m$.
The Wold decomposition therefore yields $M_B\sim_uM_z^{\oplus m}$.
In particular, the degree determines the unitary equivalence class of the multiplier.
On the Bergman space, multiplication by a nonconstant finite Blaschke product is no longer isometric.
R. G. Douglas, asked whether $M_B$ is similar to the direct sum of $m$ copies of the Bergman shift \cite{Douglas2009}.
His note added in proof records the affirmative answer of C. L. Jiang and Y. C. Li \cite{JiangLi2007}.
C. L. Jiang and D. C. Zheng \cite{JiangZheng2010} subsequently studied similarity results on weighted Bergman spaces.
Related work treats the Sobolev disc algebra and Dirichlet-type spaces \cite{WangZhaoJin2009, LiMa2022, HanLiWang2024}.
The closest one-variable antecedent for the present weight assumption is the theorem of the second author and C. L. Jiang \cite{HouJiang2025} on weighted Hardy spaces of polynomial growth.

In the classical Hardy space, tensor products of the one-variable model spaces give a simultaneous unitary equivalence with multiplicity equal to the product of the degrees.
This suggests a multivariable version of Douglas' question.
On the polydisc each $B_j$ acts on just one variable, but $\rho_\alpha$ can couple degrees in different variables.
The tensor product decomposition of the classical Hardy space supplies a candidate intertwiner.
Simultaneous similarity on $H^2_\rho(\mathbb D^d)$ requires boundedness, a lower bound, and surjectivity for the given weight.

\begin{theorem}\label{theorem5.4}
Let $B(z)=(B_1(z_1),\cdots,B_d(z_d))$ be a finite Blaschke product, where each $B_j$ is a finite Blaschke product of degree $m_j\ge1$. 
If $\rho$ satisfies \condMPG{},
then
\begin{equation}\label{eq5.1}
(M_{B_1},\cdots,M_{B_d})\sim_s(M_{z_1}^{\oplus m},\cdots,M_{z_d}^{\oplus m}),
\end{equation}
where $m=\prod\limits_{j=1}^{d}m_j$.
\end{theorem}
\begin{proof}
Assume first that all $B_j(0)=0$.
 For each $1\le j\le d$, suppose that $B_j(z_j)=\prod\limits_{k=1}^{m_j}\frac{a_{j,k}-z_j}{1-\overline{a_{j,k}}z_j}$.
An orthonormal basis of $K_{B_j}=H^2\ominus B_jH^2$ is given by
$$e_{j,1}(z_j)=\frac{\sqrt{1-|a_{j,1}|^2}}{1-\overline{a_{j,1}}z_j},\quad 
e_{j,k}(z_j)=\left(\prod\limits_{i=1}^{k-1}\frac{a_{j,i}-z_j}{1-\overline{a_{j,i}}z_j}\right)\frac{\sqrt{1-|a_{j,k}|^2}}{1-\overline{a_{j,k}}z_j},\ 2\le k\le m_j.$$
Multiplication by $B_j$ is an isometry on $H^2$, so the spaces $B_j^nK_{B_j}$ are pairwise orthogonal.
Iterating $H^2=K_{B_j}\oplus B_jH^2$ shows that the orthogonal complement after the first $N$ summands is $B_j^NH^2$.
The intersection of these complements is zero since a function in the intersection vanishes to every order at zero.
Set
$$J=\prod\limits_{j=1}^{d}\{1,\cdots,m_j\},\quad E_v(z)=\prod\limits_{j=1}^{d}e_{j,v_j}(z_j),\quad B^\alpha(z)=\prod\limits_{j=1}^{d}B_{j}(z_j)^{\alpha_j}.$$
Taking tensor products of the one-variable bases in the classical $H^2(\mathbb D^d)$ gives the complete orthonormal system $\{E_vB^\alpha:v\in J,\ \alpha\in\mathbb N^d\}$.
Thus $W_0:\bigoplus\limits_{v\in J}H^2(\mathbb D^d)\rightarrow H^2(\mathbb D^d)$, sending $z^\alpha$ in copy $v$ to $E_vB^\alpha$, is unitary.

For $\epsilon=\pm1$, consider the operator
\begin{equation}\label{eq5.2}
W_\epsilon:\bigoplus\limits_{v\in J}H_\epsilon\rightarrow H_\epsilon, \ (f_v)_{v\in J}\mapsto \sum\limits_{v\in J}E_v(f_v\circ B).
\end{equation}
For $g=e_{j,l}$ all poles lie outside the closed disc.
Choose $r>1$ so that $g$ is holomorphic on a neighborhood of the closed disc.
By Lemma \ref{lemma2.3}, we can know that $M_{E_v}$ is bounded on both spaces.
The same argument applies to $B_j$ in (\ref{eq5.1}).
By Proposition \ref{prop2.6}, $C_B$ is bounded on $H_\epsilon$ for the present coordinatewise finite Blaschke products fixing zero.
Cauchy-Schwarz in the finite sum (\ref{eq5.2})  gives
$$\|W_\epsilon(f_v)_v\|_{\epsilon}
\le\|C_B\|_{H_\epsilon}\left(\sum\limits_{v\in J}\|M_{E_v}\|^2_{H_\epsilon}\right)^{\frac{1}{2}}\|(f_v)_v\|_{\bigoplus\limits_{v\in J}H_\epsilon},$$
which shows that $W_\epsilon$ is bounded on its domains.

Pair $H_+$ with $H_-$ by $[f,g]_0=\sum\limits_{\alpha} f_\alpha\overline{g_\alpha}$ and sum the component pairings on direct sums.
Cauchy-Schwarz gives $|[f,g]_0|\le\|f\|_+\|g\|_-$.
For $f\ne0$, the choice $g_\alpha=\frac{\rho_\alpha^2f_\alpha}{\|f\|_+}$ attains equality on the reciprocal-weight unit ball.
For polynomial tuples $F,G$, the synthesis formulas coincide with classical synthesis, so unitarity of $W_0$ gives $[W_+F,W_-G]_0=[F,G]_0$.
By density the identity holds for all $F,G$, and taking the supremum over $\|G\|_{_{\bigoplus\limits_{v\in J}H_-}}\le1$ yields 
$$\|F\|_{_{\bigoplus\limits_{v\in J}H_+}}\le\|W_-\|\|W_+F\|_+.$$
Thus $W_+$ is injective and has closed range.

For any nonzero polynomial $p$, put $Q=W_0^*p$ in the classical space.
The coefficient of index $\alpha$ in component $v$ is $\langle p,E_vB^\alpha\rangle_{H^2(\mathbb D^d)}$.
If $\alpha_j>\deg_{z_j}p$ for some $j$, divisibility by $z_j^{\alpha_j}$ makes every monomial of $E_vB^\alpha$ orthogonal to $p$, so the coefficient vanishes.
Each $Q_v$ therefore has finite support, so $Q$ is a polynomial tuple and $W_+Q=W_0Q=p$.
The range is closed and contains the dense polynomials, hence $W_+$ is surjective and $\|W_+^{-1}\|\le\|W_-\|$.
For each $1\le j\le d$ and any vector $(f_v)_v\in\bigoplus\limits_{v\in J}H_\epsilon$, we have
$$M_{B_j}W_+(f_v)_v
=\sum\limits_{v\in J}B_jE_v(f_v\circ B)
=\sum\limits_{v\in J}E_v(z_jf_v\circ B)
=W_+M_{z_j}^{\oplus m}(f_v)_v.$$
Thus, we obtain $M_{B_j}W_+=W_+M_{z_j}^{\oplus m}$ for each $1\le j\le d$.
The invertibility of $W_+$ means that the tuples $(M_{B_1},\cdots,M_{B_d})$ and $(M_{z_1}^{\oplus m},\cdots,M_{z_d}^{\oplus m})$ are similar.

Finally, we remove the normalization at zero.
Choose a zero $a_j$ of each given $B_j$, take a disc automorphism $\psi_j$ with $\psi_j(0)=a_j$, and put $\widetilde{B_j}=B_j\circ\psi_j$.
Each $\widetilde{B_j}$ fixes zero and still has degree $m_j$, so the preceding steps supply an implementer $\widetilde{W}$.
Set $\psi(z)=(\psi_1(z_1),\cdots,\psi_d(z_d))$.
By Theorem \ref{thm:suff-new}, $C_\psi$ is boundedly invertible under \condMPG{}, with inverse $C_{\psi^{-1}}$.
The pointwise identity $C_\psi M_{B_j}=M_{\widetilde{B}_j}C_\psi$ shows that $W=C_{\psi}^{-1}\widetilde W$ satisfies
$$M_{B_j}W
=C_{\psi}^{-1}M_{\widetilde{B}_j}\widetilde W
=C_{\psi}^{-1}\widetilde WM_{z_j}^{\oplus m}
=WM_{z_j}^{\oplus m}.$$
This shows simultaneous similarity for arbitrary finite coordinatewise Blaschke products of positive degrees, with multiplicity $m=\prod\limits_{j=1}^{d}m_j$.
\end{proof}

Theorem \ref{theorem5.4} determines the multiplicity of the model.
Permuting the input variable also permutes the coordinate operators in that model.
Every coordinate permutation acts unitarily on the classical Hardy space of the polydisc.
Combining Theorem \ref{theorem5.4} with the regularization in Theorem \ref{thm:regularization-new} yields the following characterization.

\begin{corollary}\label{corollary5.5}
Let $\rho$ be an admissible positive weight satisfying \condMSO{}.
For $1\le j\le d$, let $B_j$ be a finite Blaschke product of degree $m_j\ge1$.
Fix $\sigma\in S_d$ and put
\[
F_j(z)=B_j(z_{\sigma(j)}),\ m=\prod\limits_{j=1}^{d}m_j,\quad M_F=(M_{F_1},\cdots,M_{F_d}).
\]
Then all the $M_{F_j}$ are bounded on $H^2_\rho(\mathbb D^d)$, and
\[
M_F\sim_s\left(M_{z_{\sigma(1)}}^{\oplus m},\cdots,M_{z_{\sigma(d)}}^{\oplus m}\right).
\]
Moreover, the following conditions are equivalent.
\begin{enumerate}
    \item $M_F\sim_s\left(M_{z_1}^{\oplus m},\cdots,M_{z_d}^{\oplus m}\right)$.
    \item $C_{P_\sigma}$ is bounded on $H^2_\rho(\mathbb D^d)$.
    \item $\sup\limits_{\alpha\in\mathbb N^d}\frac{\rho_{\sigma\cdot\alpha}}{\rho_\alpha}<\infty$.
\end{enumerate}
For fixed $B_1,\cdots,B_d$, (1) holds for every $\sigma\in S_d$ if and only if $\rho$ satisfies \condCPB{}.
\end{corollary}
\begin{proof}
Set $D_i=B_{\sigma^{-1}(i)}$ and $G_i(z)=D_i(z_i)$.
Then $G_{\sigma(j)}=F_j$, and the product of the degrees of the $D_i$ is $m$.
This relabels the $d$ equations without applying a change of variables to any function in $H^2_\rho(\mathbb D^d)$.

By Theorem \ref{thm:regularization-new} there is an admissible weight $\eta$ satisfying \condMPG{} such that $\eta\asymp\rho$.
Hence the identity $J:H^2_\rho(\mathbb D^d)\rightarrow H^2_\eta(\mathbb D^d)$ is bounded and invertible.
Write $H_\rho=H^2_\rho(\mathbb D^d)$ and $H_\eta=H^2_\eta(\mathbb D^d)$.
By Theorem \ref{theorem5.4} there is a bounded invertible $X_\eta:H_\eta^{\oplus m}\rightarrow H_\eta$ such that
\[
M_{G_i}X_\eta=X_\eta M_{z_i}^{\oplus m},\quad 1\le i\le d.
\]
Since $J$ is the identity on functions, $J^{-1}M_gJ$ is multiplication by $g$ on $H^2_\eta(\mathbb D^d)$ for $g=z_i,G_i$.
This proves boundedness of these multipliers.
Taking $X=J^{-1}X_\eta J^{\oplus m}$ and putting $i=\sigma(j)$ gives
\begin{equation}\label{equation5.3}
M_{F_j}X=XM_{z_{\sigma(j)}}^{\oplus m},\quad 1\le j\le d.
\end{equation}
The operator $X:H_\rho^{\oplus m}\rightarrow H_\rho$ is bounded and invertible, which proves the desired result.

Condition (1) means that a bounded invertible operator $W:H_\rho^{\oplus m}\rightarrow H_\rho$ satisfies $M_{F_j}W=WM_{z_j}^{\oplus m}$ for every $j$.
By \eqref{equation5.3}, this is equivalent to the existence of a bounded invertible $Y$ on $H_\rho^{\oplus m}$ satisfying 
\begin{equation}\label{equation5.4}
YM_{z_j}^{\oplus m}=M_{z_{\sigma(j)}}^{\oplus m}Y,\quad 1\le j\le d.
\end{equation}

Equivalence of (2) and (3):
The map $\alpha\mapsto\sigma\cdot\alpha$ is a bijection.
For a polynomial $p=\sum\limits_\alpha a_\alpha z^\alpha\in H_\rho$, orthogonality gives
\[
\|p\circ P_\sigma\|_\rho^2=\sum\limits_\alpha |a_\alpha|^2\rho_{\sigma\cdot\alpha}^2\le(\sup\limits_\alpha\frac{\rho_{\sigma\cdot\alpha}}{\rho_\alpha})^2\|p\|_\rho^2
\]
whenever $\sup\limits_\alpha\frac{\rho_{\sigma\cdot\alpha}}{\rho_\alpha}<\infty$ holds.
By polynomial density this map extends to a bounded operator on $H_\rho$.
Continuity of evaluation at $z$ and at $P_\sigma(z)$ identifies its extension with $C_{P_\sigma}$.
Conversely, testing a bounded $C_{P_\sigma}$ on $z^\alpha$ gives $\rho_{\sigma\cdot\alpha}\le\|C_{P_\sigma}\|_{H_\rho}\rho_\alpha$.
In particular, $\|C_{P_\sigma}\|_{H_\rho}=\sup\limits_\alpha\frac{\rho_{\sigma\cdot\alpha}}{\rho_\alpha}$.

$(2)\Rightarrow(1)$:
If $\sigma$ has order $l$, then $C_{P_\sigma}^l=I$.
Thus $C_{P_\sigma}^{-1}=C_{P_\sigma}^{l-1}$ is bounded.
For every $f\in H_\rho$ we have
\[
C_{P_\sigma}M_{z_j}f(z)=z_{\sigma(j)}f(P_\sigma(z))=M_{z_{\sigma(j)}}C_{P_\sigma}f(z).
\]
Consequently, $Y=C_{P_\sigma}^{\oplus m}$ satisfies \eqref{equation5.4}.
In particular, the single operator $W=XC_{P_\sigma}^{\oplus m}$ works for every $j$, since
\[
M_{F_j}W
=XM_{z_{\sigma(j)}}^{\oplus m}C_{P_\sigma}^{\oplus m}
=XC_{P_\sigma}^{\oplus m}M_{z_{j}}^{\oplus m}
=WM_{z_{j}}^{\oplus m}.
\]

$(1)\Rightarrow(3)$:
Take any invertible $Y$ in \eqref{equation5.4} and identify $H_\rho^{\oplus m}$ with the space of $\mathbb C^m$-valued functions $f=\sum\limits_\alpha z^\alpha v_\alpha$, $v_\alpha\in\mathbb C^m$, with $\|f\|_{H_\rho^{\oplus m}}^2=\sum\limits_\alpha \rho_\alpha^2\|v_\alpha\|_{\mathbb C^m}^2$.
For $v\in\mathbb C^m$, write $\mathbf v$ for the constant function with value $v$.
Define the linear map $A:\mathbb C^m\rightarrow\mathbb C^m$ by $Av=(Y\mathbf v)(0)$.
Iterating \eqref{equation5.4}  yields
\begin{equation}\label{equation5.5}
Y(z^\alpha \mathbf v)
=\prod\limits_{j=1}^{d}\left(M_{z_{\sigma(j)}}^{\oplus m}\right)^{\alpha_j}Y\mathbf v
=z^{\sigma\cdot\alpha}Y\mathbf v.
\end{equation}
For every vector polynomial $p(z)=v_0+\sum\limits_{\alpha\ne\mathbf 0}z^\alpha v_\alpha$, we obtain, by linearity, $Yp=Y\mathbf{v_0}+\sum\limits_{\alpha\ne\mathbf 0}z^{\sigma\cdot\alpha}Y\mathbf{v_\alpha}$ and so $(Yp)(0)=Ap(0)$. 
Density and continuity of the point evaluation give
\[
(Yf)(0)=Af(0),\ f\in H_\rho^{\oplus m}.
\]
Given $w\in\mathbb C^m$, take $f=Y^{-1}\mathbf w$.
Then $A(f(0))=w$.
Thus $A$ is onto and, by finite dimensionality, invertible.
In fact, $A^{-1}w=(Y^{-1}\mathbf w)(0)$, so
\[
\rho_{\mathbf 0}\|A^{-1}w\|_{\mathbb C^m}
\le\|Y^{-1}\mathbf w\|_{H_\rho^{\oplus m}}
\le\|Y^{-1}\|_{H_\rho^{\oplus m}}\|\mathbf w\|_{H_\rho^{\oplus m}}
\le\|Y^{-1}\|_{H_\rho^{\oplus m}}\rho_{\mathbf 0}\|w\|_{\mathbb C^m},
\]
where $\rho_{\mathbf 0}$ is the norm of the constant function 1.
Thus $\|A^{-1}\|_{\mathbb C^m}\le\|Y^{-1}\|_{H_\rho^{\oplus m}}$.
In \eqref{equation5.5} the coefficient of $z^{\sigma\cdot\alpha}$ is exactly $Av$.
Keeping just this term in the squared norm gives
\[
\rho^2_{\sigma\cdot\alpha}\|Av\|_{\mathbb C^m}^2
\le\|Y(z^\alpha\mathbf v)\|_{H_\rho^{\oplus m}}^2
\le\|Y\|^2_{H_\rho^{\oplus m}}\rho_\alpha^2\|v\|_{\mathbb C^m}^2.
\]
Since $\|Av\|_{\mathbb C^m}\ge\|A^{-1}\|_{\mathbb C^m}^{-1}\|v\|_{\mathbb C^m}$, we get
\[
\sup\limits_\alpha\frac{\rho_{\sigma\cdot\alpha}}{\rho_\alpha}
\le\|Y\|_{H_\rho^{\oplus m}}\|A^{-1}\|_{\mathbb C^m}
\le\|Y\|_{H_\rho^{\oplus m}}\|Y^{-1}\|_{H_\rho^{\oplus m}}<\infty.
\]
This proves (3) even when $Y$ mixes the $m$ summands.
Finally, \condCPB{} means exactly that (2) holds for every $\sigma\in S_d$, by Definition 
\ref{def:CPB}.
\end{proof}

\begin{corollary}\label{corollary5.6}
Let $\rho$ be an admissible positive weight satisfying \condMSO{}.
For $1\le j\le d$, let $B_j,\widetilde B_j$ be two finite Blaschke products of degree $m_j,n_j\ge1$, respectively.
For $\sigma,\tilde\sigma\in S_d$, put
\begin{align*}
F_j(z)&=B_j(z_{\sigma(j)}),\ &m=\prod\limits_{j=1}^{d}m_j,\quad &M_F=(M_{F_1},\cdots,M_{F_d})\\
L_j(z)&=\tilde B_j(z_{\tilde\sigma(j)}),\ &n=\prod\limits_{j=1}^{d}n_j,\quad &M_L=(M_{L_1},\cdots,M_{L_d}).
\end{align*}
Then
\[
M_F\sim_sM_L\Longleftrightarrow m=n\ \mbox{and}\ \sup\limits_{\alpha\in\mathbb N^d}\frac{\rho_{(\tilde\sigma\circ\sigma^{-1})\cdot\alpha}}{\rho_\alpha}<\infty.
\]
\end{corollary}
\begin{proof}
By Corollary \ref{corollary5.5}, it suffices to compare $M_{z_{\sigma(j)}}^{\oplus m}$ and $M_{z_{\tilde\sigma(j)}}^{\oplus n}$.
The joint kernel of the adjoints of $M_{z_1},\cdots,M_{z_d}$ consists of the constant functions. Indeed, every $z_jf$ has zero constant coefficient, while every nonconstant monomial belongs to some $z_jH^2_\rho(\mathbb D^d)$.
Monomial orthogonality and polynomial density give $\overline{\sum\limits_jz_jH^2_\rho(\mathbb D^d)}=(\mathbb C1)^\perp$, whence
$$\bigcap\limits_{j=1}^{d}\ker M_{z_j}^*
=\left(\overline{\sum\limits_jz_jH^2_\rho(\mathbb D^d)}\right)^\perp
=\mathbb C1,\quad 
\bigcap\limits_{j=1}^{d}\ker\left(M_{z_{\sigma(j)}}^{\oplus m}\right)^*=\left(\mathbb C1\right)^{\oplus m}.$$
For any bounded tuple $T=(T_1,\cdots,T_d)$ and $R=(R_1,\cdots,R_d)$, $Y$ is bounded and invertible such that $YT_j=R_jY$ for all $j$.
Then $T_j^*Y^*=Y^*R_j^*$.
Hence $Y^*$ maps $\bigcap\limits_{j=1}^{d}\ker R_{j}^*$ bijectively onto $\bigcap\limits_{j=1}^{d}\ker T_{j}^*$.
The two dimensions in the present case are $m$ and $n$, so similarity forces $m=n$.

Once $m=n$, the required equations for $Y$ become
\[
YM_{z_{\sigma(j)}}^{\oplus m}
=M_{z_{\tilde\sigma(j)}}^{\oplus m}Y
\Longleftrightarrow
YM_{z_i}^{\oplus m}
=
M_{z_{(\tilde\sigma\circ\sigma^{-1})(i)}}^{\oplus m}Y,\quad i=\sigma(j).
\]
The argument for \eqref{equation5.4} shows that such an invertible $Y$ exists when $\sup\limits_{\alpha\in\mathbb N^d}\frac{\rho_{(\tilde\sigma\circ\sigma^{-1})\alpha)}}{\rho_\alpha}<\infty$.
In that case one may take $Y=C_{P_\sigma}^{\oplus m}$ between the two coordinate models.
\end{proof}

\begin{example}
On the bidisc consider the weight $\rho_{p,q}=(p+1)(p+q+1)$.
It is admissible since $\rho_{p,q}\ge1$.
It also satisfies \condMPG{}), as $\log(1+x)\le x$ for $x\ge0$ gives
\begin{align*}
0&\le (p+1)\log\frac{\rho_{p+1,q}}{\rho_{p,q}}\le1+\frac{p+1}{p+q+1}\le 2,\\
0&\le (q+1)\log\frac{\rho_{p,q+1}}{\rho_{p,q}}\le\frac{q+1}{p+q+1}\le1.
\end{align*}
This weight is not uniformly comparable to a product weight.
For a product weight the quotient below equals one, whereas here
\[
\frac{\rho_{k,k}\rho_{0,0}}{\rho_{k,0}\rho_{0,k}}=\frac{2k+1}{(k+1)^2}\rightarrow0.
\]
Uniform comparability would bound this quotient away from zero.
For the transposition $\sigma=(12)$ one has $\rho_{k,0}/\rho_{0,k}=k+1$, so $\sup\limits_\alpha\frac{\rho_{\sigma\cdot\alpha}}{\rho_\alpha}=\infty$.
Taking $B_1(z)=z^2$ and $B_2(z)=z^3$ gives
\[
(M_{z_1^2},M_{z_2^3})\sim_s(M_{z_1}^{\oplus 6},M_{z_2}^{\oplus 6}),\qquad (M_{z_2^3},M_{z_1^2})\sim_s(M_{z_2}^{\oplus 6},M_{z_1}^{\oplus 6}).
\]
By Corollary \ref{corollary5.6} the two pairs are not simultaneously similar.
They have the same multiplicity, but the transposition induces an unbounded composition operator.
\end{example}

\section*{Declarations}

\noindent \textbf{Ethics approval}

\noindent Not applicable.

\noindent \textbf{Conflict of interest/Competing interests}

\noindent The authors declare that there is no conflict of interest or competing interest.

\noindent \textbf{Funding}

\noindent The second author was partially supported by the National Natural Science Foundation of China (Grant No. 12471120).

\noindent The third author was partially supported by the National Natural Science Foundation of China (Grant No. 12371129).

\noindent \textbf{Authors' contributions}

\noindent All authors contributed equally to this work.

\noindent \textbf{Availability of data and materials}

\noindent Not applicable.

\end{document}